\documentclass[12pt,article]{amsart}
\usepackage[flushleft]{threeparttable}
\usepackage{amssymb}
\usepackage{graphicx}
\usepackage{amsfonts}
\usepackage{amsthm}
\usepackage{amsmath}
\usepackage{empheq}
\usepackage[T1]{fontenc}
\usepackage[usenames,svgnames,dvipsnames]{xcolor}
\usepackage{bbm}
\usepackage{diagbox}
\usepackage{slashbox,multirow}

\usepackage{array}
\usepackage{multirow}
\usepackage{subcaption}
\usepackage{epsfig}
\usepackage{epstopdf}

	\usepackage{mathrsfs}
	\usepackage{amssymb}
	\usepackage{amsfonts}
	\usepackage{amsbsy}
	\usepackage{latexsym}
	\usepackage{amssymb,latexsym,amsmath,amsthm}
	\usepackage{xcolor}
	\usepackage{epsfig,psfrag,color}
	\usepackage[ruled,linesnumbered]{algorithm2e}
	\SetKwRepeat{Do}{do}{while}%
	\usepackage{graphicx}
\theoremstyle{plain}
\newtheorem{theorem}{Theorem}[section]
\newtheorem{lemma}[theorem]{Lemma}
\newtheorem{corollary}[theorem]{Corollary}
\theoremstyle{assumption}
\newtheorem{assumption}[theorem]{Assumption}
\theoremstyle{definition}

\newtheorem{remark}[theorem]{Remark}

\newcommand{\x}{ {\bf x}}
\newcommand{\F}{ {\bf F}}

\newcommand{\y}{{\bf y}}

\newcommand{\R}{\mathbb{R}}
\newcommand{\Z}{\mathbb{Z}}

\numberwithin{equation}{section}

\begin{document}

\title [Second-type Carleman linearization] {Second-Type Carleman Linearization of equivariant  Dynamical Systems with Permutation Symmetry}
\author{Panpan Chen}
\address{School of Data, Mathematical and Statistical Sciences, University of Central Florida, Orlando, Florida 32816}
\email{panpan.chen@ucf.edu}

\author{Qiyu Sun}
\address{School of Data, Mathematical and Statistical Sciences, University of Central Florida, Orlando, Florida 32816}
\email{qiyu.sun@ucf.edu}

\author{Nader Motee}
\address{Department of Mechanical Engineering and Mechanics, Lehigh University,  Bethlehem, PA 18015}
\email{motee@lehigh.edu}

 \date{\today}

\begin{abstract} Equivariant dynamical systems, whose dynamics are equivariant under the action of a symmetry group, arise naturally in numerous applications and exhibit rich structures in which symmetries reduce the effective dimensionality, organize solutions into invariant subspaces, and constrain the possible bifurcation behaviors.
In this paper, we propose a symmetry-aware Carleman linearization that incorporates the symmetry structure of the dynamical system to reduce the number of auxiliary variables introduced during linearization, while retaining the exponential convergence of its finite-section approximation.

Carleman linearization is commonly classified into two types: one performed around an equilibrium point and the other around the initial state of the dynamical system. In this paper, we introduce a novel Carleman linearization of the second type for nonlinear dynamical systems whose governing vector field is analytic in a neighborhood of the linearization point, and prove that its finite-section approximation converges exponentially over a finite time interval whenever the initial state lies not too far away from the linearization point.
Numerical experiments on the Lorenz–96 system are performed to demonstrate the effectiveness of the proposed  Carleman linearization and to compare its performance with that of the conventional Carleman linearization.
 \end{abstract}

\maketitle

\section{Introduction}
Dynamical system is one of the most  popular  field in mathematics  with applications in many fields of science and engineering
\cite{Golubitsky1985, Katok1995, Perko2006}.
An important class of dynamical systems consists of those that are equivariant under  a general linear subgroup ${\mathcal G}$, meaning that applying an action of ${\mathcal G}$ to an initial produces a trajectory obtained by applying the same group action to the original trajectory. This equivariance property may reduce the effective dimensionality of the system by identifying dynamically equivariant states, organize trajectories into invariant manifolds associated with the permutation subgroup ${\mathcal G}$, and restrict the types of bifurcations and coherent structures that may arise \cite{Acebron2005, Field2007, 
Field1980, Golubitsky2003, Golubitsky1985, May1975,  Reichenbach2007}.
In this paper,  we consider the following ${\mathcal G}$-equivariant dynamical systems
\begin{equation}\label{group.original.eq}
    \dot{\x}(t)=\F(t,\x),\  t\ge 0\  \ {\rm with \ the \ initial}\ \ {\bf x}(0)={\bf  x}_0\in {\mathbb R}^d
\end{equation}
such that
\begin{equation}\label{group.symmetry.def}
   \F(t, {\bf P}\x)={\bf P} \F(t,\x),\  t\ge 0 \  \ {\rm for \ all}\ \  {\bf P}\in {\mathcal G},
\end{equation}
where  ${\bf x}=[x_1, \ldots, x_d]^\top\in {\mathbb R}^d$ and 
${\mathcal G}$ is a subgroup of the {\em permutation} group 
 ${\mathcal S}_d$ that consists of all permutations of the state variables $x_p, 1\le p\le d$.
The requirement \eqref{group.symmetry.def} is trivial, provided that ${\mathcal G}$ consists solely of the identity permutation. 
Our  illustrative  example 
of  the group-equivariant dynamical systems \eqref{group.original.eq}
is the ${\mathcal C}_d$-equivariant Lorenz-96 system  described by 
\begin{equation}\label{Lorenz96.def}
\dot{x}_p = (x_{p+1} - x_{p-2})x_{p-1} - x_p + F,
\ \ 1\le p\le d,
\end{equation}
 with the standard periodic indexing convention
 $x_{d+1}=x_1, x_0=x_d$ and $x_{-1}=x_{d-1}$ adopted,  
 where $d\ge 4$, the constant $F$ is  an external forcing value into the system, and
 ${\mathcal C}_d$ is the cyclic group generated by the cyclic permutation
 $x_1\rightarrow x_2\rightarrow \cdots \rightarrow x_d\rightarrow x_1$
 \cite{Karimi2010, Liu2025, Lorenz1996, Ott2004, Wilk2005}.

Driven by recent advances in theoretical analysis as well as numerical and algorithmic techniques, Carleman linearization has re‑emerged as a leading approach for lifting nonlinear dynamical systems into a linear paradigm, thereby enabling the applications of linear‑systems tools in inherently nonlinear settings \cite{Akiba2023, amini2021error, Amini2022, Boreale2026,  forets2017explicit, Jennings2025, kowalski1991nonlinear, liu2021efficient, Motee2026, Sasaki2026, WangJungersOng2023, Wu2024}. 
Viewed as the dynamical‑systems analogue of the Maclaurin expansion for analytic functions, the Carleman linearization provides  a systematic and increasingly powerful framework for interpreting nonlinear dynamics through their infinite‑dimensional linear counterparts. Moreover it has emerged as a key tool in quantum computing where its linear embedding of nonlinear systems facilitates the application of quantum simulation and quantum linear-algebra techniques.
   The key idea in the Carleman linearization is to introduce and  decouple  auxiliary variables
  ${\bf x}^{\pmb \alpha}, {\pmb \alpha}\in {\mathbb Z}_{++}^d$, of the state variable ${\bf x}$ of the original dynamical system. Here
 we use  $\Z_{++}^d$  
to denote the set of all nonzero $d$-tuple of nonnegative integers and  define ${\bf x}^{\pmb \alpha}=x_1^{\alpha_1}\ldots x_d^{\alpha_d}$ for $\x=[x_1,x_2,\dots, x_d]^\top \in \R^d$ and $\pmb\alpha=[\alpha_1,\alpha_2,\dots,\alpha_d]^\top\in \Z_{++}^d$.

Let ${\mathbb Z}_{++}^d/{\mathcal G}$ be the the orbit space induced by actions in the  permutation subgroup ${\mathcal G}$, denote 
the  cardinality  of the group ${\mathcal G}$
by  $\kappa_{\mathcal G}$,  and define the orbit average of all symmetric transformations of the  monomial ${\bf x}^{\pmb \alpha}$
in the group ${\mathcal G}$ by 
 \begin{equation}\label{yalpha.def}
    y_{{\pmb \alpha}} :=   
    \frac{1}{\kappa_{\mathcal{G}}}\sum_{{\bf P}\in \mathcal{G}}\x^{{\bf P}\pmb\alpha},\ \  {\pmb \alpha}\in {\mathbb Z}_{++}^d/{\mathcal G}.\end{equation}
    In this paper, we {\bf couple} Carleman linearization with the equivariance of the ${\mathcal G}$-equivariant dynamical system \eqref{group.original.eq}, and 
consider the  linear dynamical system   for the auxiliary ${\mathcal G}$-invariant homogeneous polynomial variables
$y_{{\pmb \alpha}},  {\pmb \alpha}\in {\mathbb Z}_{++}^d/{\mathcal G}$,
 instead of the {\bf full} collection of monomials ${\bf x}^{\pmb \alpha}, {\pmb \alpha}\in {\mathbb Z}_{++}^d$, in the standard Carleman linearization; see \eqref{yalpha.eq2}, \eqref{yalpha.eq3}  and \eqref{yalpha.eq4}.

Carleman linearization is commonly classified into two types: the first is performed around an equilibrium point, while the second is performed around the initial state of the dynamical system. After an appropriate normalization, both approaches reduce to a linearization based on those monomials ${\bf x}^{\pmb \alpha}$, $\pmb \alpha \in {\mathbb Z}_{++}^{d}$, and the distinction between those two types lies in whether the equilibrium-point condition \begin{equation}\label{group.equilibrium.eq1} \F(t,{\bf 0})={\bf 0}, \qquad t\geq 0, \end{equation} is satisfied or {\bf not}. In both cases, however, the initial state is assumed to be not far away from the point about which the linearization is performed, and hence  after normalization, we may assume that 
\begin{equation} \label{initialrequirement}
\|{\bf x}(0)\|_\infty:=\max_{1\le p\le d} | x_p(0)| < R_0 \end{equation} 
where $R_0$ is a positive constant of moderate size that characterizes the neighborhood of the linearization point.

Under the equilibrium point assumption
\eqref{group.equilibrium.eq1}
for the governing field ${\bf F}$, 
we observe that the state matrix 
${\bf A}(t)$ in the  infinite-dimensional linear dynamical system 
 \eqref{yalpha.eq4} associated with the Carleman linearization
 is block‑upper‑triangular.
In the absence of the equilibrium condition \eqref{group.equilibrium.eq1}, the  state matrix 
${\bf A}(t)$ in  \eqref{yalpha.eq4}
 is generally {\bf not} block‑upper‑triangular, which prevents us from applying the techniques in \cite{Amini2022, chen2025b, Motee2026} to establish exponential convergence of its finite‑section approximation, even though our numerical simulations in \cite{chen2025b} indicate that such convergence may still occur. This leads us to introduce the following extended state variable $\tilde {\bf x}:=[{\bf x}^\top, x_{d+1}]^\top$ and consider 
the following 
 dynamical system 
\begin{equation}\label{newdynamical.def}
\dot{\tilde {\bf x}}=\tilde {\bf F}(t, \tilde {\bf x})  \  \ {\rm with \  the\ initial}
\ \ \tilde {\bf x}(0)=\left[\begin{array}{c} 
{\bf x}_0\\  a \end{array}\right], 
\end{equation}
where $a$ is an appropriate nonzero number not too far from zero,
 ${\bf F}(t, {\bf x})$ are given in 
\eqref{group.original.eq},
and 
\begin{equation} \label{newdynamical.eq1}
\tilde {\bf F}(t, \tilde {\bf x})=\left[\begin{array}{c}
a^{-1} {\bf F}(t, {\bf 0}) x_{d+1}+ {\bf F}(t, {\bf x})-{\bf F}(t, {\bf 0})\\
0
\end{array}\right]
\end{equation}
c.f., different extended variables in  \cite{Motee2026} for Carleman-Fourier linearization   and
in \cite{Belabbas2023, Ko2025} for super-linearization of polynomial dynamical systems; and see   \eqref{main.thm.eq2} and Remark \ref{aselection.rem} on the selection of the constant $a$. 
We observe that the  dynamical system  \eqref{newdynamical.def}
 has the origin as its equilibrium point, and  with the initial
 $\tilde {\bf x}(0)=[{\bf x}_0^\top, a]^\top$,
 its extended state variable 
 $\tilde {\bf x}$  coincides with $[{\bf x}^\top, a]^\top$, where ${\bf x}$
is  the state variable of the original dynamical system \eqref{group.original.eq}.
Furthermore, one may verify that 
the dynamical system 
\eqref{newdynamical.def} is $\tilde {\mathcal G}$-equivariant, where  
$$\tilde {\mathcal G} := \{{\rm diag}({\bf P}, 1): \ {\bf P}\in {\mathcal G}\}$$
is a subgroup of the symmetric group ${\mathcal S}_{d+1}$. 
For the linearization of the  $\tilde {\mathcal G}$-equivariant dynamical system \eqref{newdynamical.def},  we define
the $\tilde {\mathcal  G}$-invariant homogeneous polynomial variables
\begin{equation}  \label{newdynamical.eq2}
y_{{\pmb \alpha}, m}= x_{d+1}^m  y_{\pmb\alpha}\  \  {\rm for \ all}\  {\pmb \alpha}\in {\mathbb Z}_+^d/{\mathcal G}
\ {\rm and}  \ m\in {\mathbb Z}_+, 
\end{equation}
and  derive a  linear dynamical system governing their evolution; see 
 \eqref{yalpham.eq12} and  \eqref{yalpham.eq13}.
In comparison with the conventional  linearization \eqref{yalpha.eq4}, the most crucial distinction is that 
 the state matrix 
${\bf C}(t)$
 in the  proposed Carleman linearization \eqref{yalpham.eq13} is block‑upper‑triangular, while the corresponding state matrix  ${\bf A}(t)$ in the conventional Carleman linearization \eqref{yalpha.eq4} is {\bf not} when the origin  is not an equilibrium point
 of  the ${\mathcal G}$-equivariant dynamical system \eqref{group.original.eq}.

The proposed Carleman linearization \eqref{yalpham.eq12} and \eqref{yalpham.eq13} for the 
${\mathcal G}$-equivariant dynamical system is infinite‑dimensional. A natural approach is  to study its finite‑section approximation \eqref{finitesection.def} and determine whether the solutions of the truncated  system \eqref{finitesection.def} provide accurate approximations to the original homogeneous polynomial variables. In Theorem \ref{main.thm} and Remark \ref{main.rem}, we show that for any given $k\ge 1$, 
${\mathcal G}$-invariant homogeneous polynomials ${y}_{\pmb \alpha}, {\pmb \alpha}\in {\mathbb Z}_{+, k}^d/{\mathcal G}$ can be exponentially approximated by  the corresponding term  ${ y}_{\pmb \alpha, 0, N}$ in the finite-section approximation \eqref{finitesection.def} in some time range  as the truncation order $N$ of the finite-section approximation tends to infinity.   In  particular, there exist $T^*>0$  and $r(t)\in (0, 1)$ independent on $k\ge 1$ and a positive constant depending only on $k\ge 1$ such that
\begin{equation} \label{approximation.eq0} |y_{\pmb \alpha, 0, N}(t)-{\bf y}_{\pmb \alpha}(t)|\le  C_k (r(t))^N \ \ {\rm for \ all}\  0\le t< T^* \ {\rm and} \ N\ge k; \end{equation}
see \eqref{convergence.eq3}.
Using the above estimate for ${y}_{\pmb \alpha}, {\pmb \alpha}\in {\mathbb Z}_{+, k}^d/{\mathcal G}$, together with the initial ${\bf x}_0$
of the ${\mathcal G}$-equivariant dynamical system \eqref{group.original.eq},  we develop in Appendix \ref{appendix.A}
 a procedure to construct  
 an approximation of the state  ${\bf x}$ over a time range. The procedure first identifies the appropriate ${\mathcal G}$-orbit via Hilbert–Noether invariant theory and then uses the initial state to select the correct representative within the orbit.

The rest of this paper is organized as follow.  In Section \ref{carleman.section}, we couple
Carleman linearization of the second type  with symmetry for 
the ${\mathcal G}$-equivariant dynamical system
\eqref{group.original.eq}; see 
 \eqref{yalpham.eq12} and \eqref{yalpham.eq13}.
In Section \ref{finitesection.section}, we explore the exponential convergence
of the finite-section approximation \eqref{finitesection.def} of the proposed Carleman linearization  \eqref{yalpham.eq12} and \eqref{yalpham.eq13}.
Numerical experiments on the Lorenz–96 system are presented in Section \ref{simulation.section} to demonstrate the effectiveness of the proposed Carleman linearizations \eqref{yalpham.eq12} and \eqref{yalpham.eq13}, and to compare the  convergence performance with that of the conventional Carleman linearization.
The proof of our main exponential convergence conclusion is presented in Section 
\ref{proof.section}.

{\bf Notation:}\   $\Z_{+}$ is  the set of all nonnegative integers;
$\Z_+^d$ denotes the set of all $d$-tuple of nonnegative integers;  
 $\Z_{++}^d=\Z_{+}^d\setminus \{\textbf{0}\}$ contains all
nonzero
$d$-tuple of nonnegative integers; and
$\Z_{+,k}^d=\{\pmb\alpha\in \Z_{+}^d\ |\ |\pmb\alpha|=k\}$
consists of  all $d$-tuple of nonnegative integers of order $k$, where  the order
of $\pmb\alpha=[\alpha_1,\alpha_2,\dots,\alpha_d]\in \Z_{+}^d$ is defined by $|\pmb\alpha|=\alpha_1+\alpha_2+\dots+\alpha_d$.
 For $\x=[x_1,x_2,\dots, x_d]^\top \in \R^d$ and $\pmb\alpha=[\alpha_1,\alpha_2,\dots,\alpha_d]\in \Z_{+}^d$, we set $\x^{\pmb\alpha}=\prod_{p=1}^dx_p^{\alpha_p}$, 
 define its $p$-norm by $\|{\bf x}\|_p=\big(\sum_{p=1}^d |x_p|^p\big)^{1/p}$ for $1\le p<\infty$ and $\|{\bf x}\|_p=\sup_{1\le p\le d} |x_p|$ for $p=\infty$, 
and  denote the  standard inner product
on ${\mathbb R}^d$ by $\langle \cdot, \cdot\rangle$.

\section{Carleman Linearization  Of Group-equivariant Dynamical Systems} 
\label{carleman.section}

Let ${\mathcal G}$ be a subgroup of the permutation group ${\mathcal S}_d$.
For the Carleman linearization of the ${\mathcal G}$-equivariant dynamical system
\eqref{group.original.eq},  we assume that
the governing field ${\bf F}$ is analytic around the origin and the  coefficients of its  Maclaurin expansion
\begin{equation}\label{group.mac.coeffs}
    \F(t,\x)=\sum_{\pmb\beta\in \Z_{+}^d}\F_{\pmb\beta}(t)\x^{\pmb\beta}, \ t\geq 0,
\end{equation} 
have exponential decay (growth):

\begin{assumption}\label{group.assumption}
 There exist positive constants $D_0, D_1, D_2>0$ and  $R>0$  such that 
 \begin{equation}\label{group.assumption0}
    \sup_{t\geq 0}\|\F_{\bf 0}(t)\|_1\leq D_0,
\end{equation}
\begin{equation}\label{group.assumption1}
    \sup_{t\geq 0}\sum_{\pmb\beta\in \Z_{+,1}^d}\|\F_{\pmb \beta}(t)\|_1\leq D_1 R^{-1}, 
\end{equation}
and 
\begin{equation}\label{group.assumption2}
    \sup_{t\geq 0}\sum_{\pmb\beta\in \Z_{+,k}^d}\|\F_{\pmb \beta}(t)\|_1\leq D_2 R^{-k}, \ \ k\geq 2.
\end{equation}
\end{assumption}

The above requirement on the governing field 
${\bf F}$ of a dynamical system
 is imposed in \cite{Amini2022, chen2025b}  with the constants $D_0, D_1, D_2$
 being replaced  by their maximal values.

For the governing field ${\bf F}$ of the ${\mathcal G}$-equivariant dynamical system
\eqref{group.original.eq} with the Maclaurin expansion  \eqref{group.mac.coeffs}, we have
$$     \F(t,{\bf P}\x)
    =\sum_{\pmb\beta\in \Z^d_{+}}\F_{{\bf P}\pmb\beta}(t)({\bf P}\x)^{{\bf P}\pmb\beta}=\sum_{\pmb\beta\in \Z^d_{+}}\F_{{\bf P}\pmb\beta}(t)\x^{\pmb\beta} \  \ {\rm for \ all }\ {\bf P}\in {\mathcal G},
$$
where the first equality holds as every  ${\bf P}\in {\mathcal G}$ is a permutation.
 Therefore the ${\mathcal G}$-equivalence requirement 
 \eqref{group.symmetry.def} for the governing field ${\bf F}$ is satisfied if and only if 
 \begin{equation}\label{coefficientinvariance}
\F_{{\bf P}\pmb\beta}(t)= {\bf P} \F_{\pmb\beta}(t), \ t\ge 0 \ \ {\rm for \ all}\ \ 
{\bf P}\in {\mathcal G} \ \ {\rm  and} \ \  {\pmb \beta}\in {\mathbb Z}_+^d.
\end{equation}

For  $\pmb\alpha\in \Z ^d_{+, k}, k\ge 1$, we  denote 
its ${\mathcal G}$-equivalence class 
by
$$[\pmb\alpha]:=\{{\bf P}\pmb\alpha\ |\ {\bf P}\in \mathcal{G}\}\subset {\mathbb Z}_{+, k}^d,$$
and the cardinality of the ${\mathcal G}$-equivalence class $[\pmb \alpha]$ by  $\kappa_{\pmb \alpha}$.  We   refer to the collections of the ${\mathcal G}$-equivalence classes in ${\mathbb Z}_{++}^d$ and ${\mathbb Z}_{+, k}^d$
as  their orbit spaces  of the ${\mathcal G}$-equivalence,  
and denote them by ${\mathbb Z}_{++}^d/{\mathcal G}$ and  ${\mathbb Z}_{+, k}^d/{\mathcal G}$ respectively.  For the ${\mathcal G}$-equivariant dynamical system \eqref{group.original.eq},  we obtain from \eqref{coefficientinvariance} that
 the coefficients ${\bf F}_{\pmb \beta}, {\pmb \beta}\in [\pmb\alpha]$, in the  Maclaurin expansion
\eqref{group.mac.coeffs}  are  {\bf completely} determined by 
  ${\bf F}_{\pmb \alpha}, {\pmb \alpha}\in {\mathbb Z}_+^d$.

\begin{remark}\label{Assumption.remark}
By  the interdependence relation \eqref{coefficientinvariance} for
 the coefficients
 ${\bf F}_{\pmb \beta}(t), {\pmb \beta}\in {\mathbb Z}_+^d$, in the Maclaurin expansion \eqref{group.mac.coeffs}, we see that
\begin{equation} \label{assumption.remark.eq1}
    \|\F_{{\bf P}\pmb\beta}(t)\|_1= \|\F_{\pmb\beta}(t)\|_1, \ t\ge 0, 
\end{equation}
holds for all ${\bf P}\in {\mathcal G}$ and $\pmb\beta\in {\mathbb Z}_+^d$, which implies that
\begin{equation*}
     \sum_{\pmb\beta\in \Z_{+,k}^d}\|\F_{\pmb \beta}(t)\|_1  =  \sum_{\pmb\beta\in \Z^d_{+,k}/\mathcal{G}}\sum_{\pmb\alpha\in [\pmb\beta]}\|\F_{\pmb\alpha}(t)\|_1\\
      =       \sum_{\pmb\beta\in \Z^d_{+,k}/\mathcal{G}}\kappa_{\pmb\beta}\|\F_{\pmb\beta}(t)\|_1.
\end{equation*}
Hence  we can reformulate the requirements \eqref{group.assumption1}
and \eqref{group.assumption2} in 
Assumption 
 \ref{group.assumption}
 on 
 the coefficients
 ${\bf F}_{\pmb \beta}(t), {\pmb \beta}\in {\mathbb Z}_+^d$, 
 as follow: 
\begin{equation}\label{group.assumption1+}
    \sup_{t\geq 0}\sum_{\pmb\beta\in \Z_{+,1}^d/\mathcal{G}}  \kappa_{\pmb\beta} \|\F_{\pmb \beta}(t)\|_1\leq D_1 R^{-1} 
\ \ {\rm and} \ \
    \sup_{t\geq 0}\sum_{\pmb\beta\in \Z_{+,k}^d/\mathcal{G}} \kappa_{\pmb\beta}\|\F_{\pmb \beta}(t)\|_1\leq D_2 R^{-k}, \ \ k\geq 0.
\end{equation}
\end{remark}

Let ${\bf x}$ be 
the state vector  in the dynamical system \eqref{group.original.eq} with initial ${\bf x}_0$,
and
 $y_{{\pmb \alpha}}, {\pmb \alpha}\in {\mathbb Z}_{++}^d$ be the ${\mathcal G}$-invariant homogeneous polynomials in \eqref{yalpha.def}, and set
 $$y_{{\pmb \alpha}}^0=  \frac{1}{\kappa_{\mathcal{G}}}\sum_{{\bf P}\in \mathcal{G}}\x_0^{{\bf P}\pmb\alpha}.$$
 We remark that  
 the  ${\mathcal G}$-invariant homogeneous polynomials are well-defined since
 \begin{equation} \label{yalpha.eq1} y_{\pmb\beta}= y_{\pmb \alpha} = \frac{1}{\kappa_{\pmb \alpha}}\sum_{\pmb\gamma\in [\pmb\alpha]}\x^{\pmb\gamma} \ \ {\rm for \ all}\ 
 {\pmb \beta}\in [{\pmb \alpha}] \  {\rm and}\  {\pmb \alpha}\in {\mathbb Z}_{++}^d.
\end{equation}
Let $\{{\bf e}_p| 1\le p\le d\}$ be the standard basis of ${\mathbb R}^d$, 
 and denote  the standard inner product on ${\mathbb R}^d$ by $\langle \cdot, \cdot\rangle$. 
 For ${\pmb \alpha}\in {\mathbb Z}_{+, k}/{\mathcal G}$ with $k\ge 1$, 
 applying  the group property for the permutation subgroup ${\mathcal G}$ and the identity
${\bf x}^{{\bf P} {\pmb \alpha}}=({\bf P}^{-1}{\bf x})^{\pmb \alpha}$
for ${\bf P}\in {\mathcal G}$, we have
    \begin{eqnarray*}
    \dot y_{\pmb \alpha}(t)&=& \frac{1}{\kappa_{\mathcal{G}}}\frac{d}{dt}\sum_{{\bf P}\in \mathcal{G}} \x^{{\bf P}\pmb\alpha}(t)
    =\frac{1}{\kappa_{\mathcal{G}}}\frac{d}{dt}\sum_{{\bf Q}\in \mathcal{G}} ({\bf Q} \x)^{\pmb\alpha}(t)\nonumber\\
    &= & \frac{1}{\kappa_{\mathcal{G}}}\sum_{{\bf Q}\in \mathcal{G}}\sum_{p=1}^d \langle {\pmb \alpha}, {\bf e}_p\rangle ({\bf Q}\x)^{\pmb\alpha-\mathbf{e}_p}(t)\langle {\bf Q}\dot\x(t), {\bf e}_p\rangle. 
    \end{eqnarray*}
For the convenience, we set $y_{\bf 0}(t)=1$  and ${\bf F}_{\pmb \beta}(t)=\textbf{0}$ for all $ {\pmb\beta}\in {\mathbb Z}^d\backslash {\mathbb Z}_+^d$. 
Next using Maclaurin expansion 
\eqref{group.mac.coeffs}
for the governing field ${\bf F}$ and  the invariance property \eqref{coefficientinvariance} for its Maclaurin coefficients, we obtain
    \begin{eqnarray*}
        \dot y_{\pmb \alpha}(t)
     &=& \frac{1}{\kappa_{\mathcal{G}}}\sum_{{\bf Q}\in \mathcal{G}}\sum_{p=1}^d \langle {\pmb \alpha}, {\bf e}_p\rangle \x^{{\bf Q}^{-1}(\pmb\alpha-\mathbf{e}_p)}(t)\times \Bigg\{\sum_{l=0}^{\infty}\sum_{\pmb\beta\in \Z_{+,l}^d}\langle {\bf Q}\F_{{\bf Q}^{-1}\pmb\beta}(t), {\bf e}_p\rangle \x^{{\bf Q}^{-1}\pmb\beta}(t)\Bigg\}\nonumber\\
          &=& \frac{1}{\kappa_{\mathcal{G}}}
          \sum_{l=0}^{\infty}\sum_{\pmb\beta\in \Z_{+,l}^d}\sum_{p=1}^d \langle {\pmb \alpha}, {\bf e}_p\rangle \langle \F_{\pmb\beta}(t), {\bf e}_p\rangle  \sum_{{\bf Q}\in \mathcal{G}}  \x^{{\bf Q}^{-1}(\pmb\alpha+{\pmb \beta}-\mathbf{e}_p)}(t) \\       
     &=& \frac{1}{\kappa_{\mathcal{G}}}
     \sum_{l=k-1}^{\infty} \sum_{\pmb\gamma\in \Z_{+,l}^d}\sum_{p=1}^d
     \langle {\pmb \alpha}, {\bf e}_p\rangle \langle 
      \F_{\pmb\gamma-{\pmb \alpha}+{\bf e}_p}(t), {\bf e}_p\rangle\sum_{{\bf Q}\in \mathcal{G}}\x^{{\bf Q}^{-1}\pmb\gamma}(t)\nonumber\\  
        &=& \sum_{l=k-1}^{\infty}\sum_{\pmb\gamma\in \Z_{+,l}^d}\sum_{p=1}^d
         \langle {\pmb \alpha}, {\bf e}_p\rangle \langle 
      \F_{\pmb\gamma-{\pmb \alpha}+{\bf e}_p}(t), {\bf e}_p\rangle  y_{\pmb\gamma}(t).\end{eqnarray*}
  Then combining the above equality with \eqref{yalpha.eq1}, we       
  establish  the following  dynamical system  governing the evolution of 
      ${\mathcal G}$-invariant homogeneous polynomials $y_{\pmb \alpha}, {\pmb\alpha}\in {\mathbb Z}_{++}/{\mathcal G}$ in \eqref{yalpha.def}:    
      \begin{eqnarray} \label{yalpha.eq2}
      \dot y_{\pmb \alpha}(t)
           & = & \sum_{l=k}^{\infty}\sum_{\pmb\beta\in \Z_{+,l}^d/\mathcal{G}}\Bigg[\sum_{\pmb\gamma\in[\pmb\beta]}\sum_{p=1}^d
     \langle {\pmb \alpha}, {\bf e}_p\rangle \langle 
      \F_{\pmb\gamma-{\pmb \alpha}+{\bf e}_p}(t), {\bf e}_p\rangle \Bigg] y_{\pmb\beta}(t)\nonumber \\
   & &    +   \sum_{\pmb\beta\in \Z_{+,k-1}^d/\mathcal{G}}
      \Bigg[
      \sum_{{\pmb \alpha}-{\bf e}_p\in [{\pmb \beta}]} 
      \langle {\pmb \alpha}, {\bf e}_p\rangle\langle {\bf F}_0(t), {\bf e}_p\rangle\Bigg] y_{{\pmb \beta}}(t),
          \nonumber  \\ 
       & =: &    \sum_{l=k}^{\infty}\sum_{\pmb\beta\in \Z_{+,l}^d/\mathcal{G}}
       A_{\pmb \alpha, \pmb \beta} y_{\pmb \beta}+ 
       \sum_{\pmb\beta\in \Z_{+,k-1}^d/\mathcal{G}}
       A_{\pmb \alpha, \pmb \beta} y_{\pmb \beta}, \ \ {\pmb \alpha}\in {\mathbb Z}_{+, k}^d/{\mathcal G},
  %
\end{eqnarray}
or equivalently the following  dynamical systems governing the evolution of the collections
 $\y_{k}=[y_{{\pmb\alpha}}]_{\pmb\alpha\in \Z_{+, k}^d/\mathcal{G}}$ of ${\mathcal G}$-invariant homogeneous polynomials of degree $k$:
\begin{equation} \label{yalpha.eq3}\dot {\bf y}_{k}= {\bf A}_{k,k-1} {\bf y}_{k-1}(t)+ \sum_{l=k}^\infty {\bf A}_{k, l} {\bf y}_{l}(t) \ \  {\rm with \ the \ initial} \ {\bf y}_k(0)= {\bf y}_k^0, \ k\ge 1,
\end{equation}
where we set ${\bf y}_{\bf 0}=1$,   $\y_{k}^0=[y_{{\pmb\alpha}}^0]_{\pmb\alpha\in \Z_{+, k}^d/\mathcal{G}}$, and
${\bf A}_{k,l}=  [A_{\pmb\alpha, \pmb\beta}(t)]_{\pmb\alpha\in \Z_{+,k}^d/\mathcal{G}, \pmb\beta\in \Z_{+,l}^d/\mathcal{G}}$ for 
$l\ge k-1\ge 0$.

By \eqref{yalpha.eq3}, we can lift  the  ${\mathcal G}$-equivariant dynamical system \eqref{group.original.eq} into the following nonhomogeneous  infinite-dimensional linear  dynamical system:
\begin{equation}\label{yalpha.eq4}
    \Dot{\textbf{y}}(t)=\textbf{A}(t)\textbf{y}(t)+\textbf{b}(t), \ \ t\ge 0 \ \ {\rm with\ the \ initial}\ {\bf y}(0)= {\bf y}^0,
\end{equation}
where ${\bf y}=[{\bf y}_{1}^\top, {\bf y}_{2}^\top, \ldots]^\top $,
${\bf y}^0=[({\bf y}_{1}^0)^\top, ({\bf y}_{2}^0)^\top, \ldots]^\top $,
 $\textbf{b}(t)= [{\bf b}_1(t)^\top, {\bf 0}, \ldots]^\top  $ with 
 ${\bf b}_1(t)=[\langle {\bf F}_0(t), {\pmb \alpha}\rangle ]_{{\pmb \alpha}\in {\mathbb Z}^d_{+, 1}/{\mathcal G}}$, and 
 \begin{equation} \label{yalpha.eq5} 
\textbf{A}(t)=
\begin{bmatrix}
    \mathbf{A}_{1,1}(t) & \textbf{A}_{1,2}(t)  & \cdots & \cdots&\textbf{A}_{1, N-1}(t)& \textbf{A}_{1, N}(t)  & \cdots\\
     \textbf{A}_{2,1}(t) &\textbf{A}_{2,2}(t)  & \cdots & \cdots
     & \textbf{A}_{2, N-1}(t)&\textbf{A}_{2, N}(t)  & \dots\\
        &  \ddots  & \ddots & \ddots& \vdots & \vdots & \ddots \\
           & & \ddots  & \ddots & \vdots & \vdots & \ddots \\
                       &  & &\ddots&\textbf{A}_{N-1,N-1}(t)& \textbf{A}_{N-1,N}(t) & \ddots\\
           &  & &&\textbf{A}_{N,N-1}(t)& \textbf{A}_{N,N}(t) & \ddots \\
       & & & & &\ddots & \ddots
\end{bmatrix}.
\end{equation}
We remark that
for the {\bf special} case that  ${\mathcal G}$ is trivial, i.e., ${\mathcal G}$ 
 ${\mathcal G}$ consists solely of the identity permutation, 
 the above infinite-dimensional  dynamical system  reduces to  
the classical Carleman linearization 
  \cite{amini2021error, Amini2022, Carleman1932,  forets2017explicit, 
 kowalski1991nonlinear, liu2021efficient,   
 Wu2024}.
 
 In the absence of the equilibrium condition \eqref{group.equilibrium.eq1}, the state matrix 
${\bf A}(t)$
 in \eqref{yalpha.eq4} is typically not block‑upper‑triangular. This structural obstruction prevents the direct use of the techniques developed in \cite{Amini2022, chen2025b} to prove the exponential convergence of the  finite‑section approximation.
 This inspires us to introduce the extended state $\tilde {\bf x}=[{\bf x}^\top, x_{d+1}]^\top$
 that satisfies the  dynamical system
 \eqref{newdynamical.def}, and consider its linearization,
 which is our proposed  second-type Carleman linearization.

 Let $ y_{{\pmb \alpha}, m}, {\pmb \alpha}\in {\mathbb Z}_+^d, m\ge 0$, be as in \eqref{newdynamical.eq2}. Following the argument used to establish \eqref{yalpha.eq2}, 
 we can show that   
 \begin{equation} \label{yalpham.eq10}
 \dot y_{\pmb \alpha, m}(t)=0
 \end{equation}
 if ${\pmb \alpha}={\bf 0}$, and
      \begin{equation} \label{yalpham.eq11}
      \dot y_{\pmb \alpha, m}(t)
       =   \sum_{l=k}^{\infty}\sum_{\pmb\beta\in \Z_{+,l}^d/\mathcal{G}}
       A_{\pmb \alpha, \pmb \beta} y_{\pmb \beta, m}+ a^{-1}
       \sum_{\pmb\beta\in \Z_{+,k-1}^d/\mathcal{G}}
       A_{\pmb \alpha, \pmb \beta} y_{\pmb \beta, m+1}
  %
\end{equation}
if ${\pmb \alpha}\in {\mathbb Z}_{+, k}^d/{\mathcal G}$ for some $k\ge 1$, where $A_{{\pmb \alpha}, {\pmb \beta}}$ are given in \eqref{yalpha.eq2}.  Grouping those
 $\tilde {\mathcal G}$-invariant homogeneous polynomials of degree $k$ together yields 
\begin{eqnarray}  \label{yalpham.eq12}
\dot {\bf z}_k & = & 
\left [\begin{array}{c}
\dot {\bf y}_{0, k}  \\
\dot {\bf y}_{1, k-1}\\
  \vdots\\
 \dot {\bf y}_{k, 0}
\end{array}\right]=
\left [\begin{array}{ccccc}
{\bf 0} &  \\
a^{-1} {\bf A}_{1, 0} & {\bf A}_{1, 1}\\
 & \ddots & \ddots\\
 & & a^{-1} {\bf A}_{k, k-1} & {\bf A}_{k, k}
\end{array}\right]
\left [\begin{array}{c}
 {\bf y}_{0, k}  \\
 {\bf y}_{1, k-1}\\
  \vdots\\
 {\bf y}_{k, 0}
\end{array}\right]\nonumber\\
& & + \sum_{l=k+1}^\infty  \left [\begin{array}{cccccc}
{\bf 0} &  \cdots & {\bf 0} &  \\
& &  & {\bf A}_{1, l-k+1}\\
 && & & \ddots\\
 & & &  & &  {\bf A}_{k, l}
\end{array}\right]
\left [\begin{array}{c}
{\bf y}_{0, l}\\
\vdots\\
 {\bf y}_{l-k+1, k-1}\\
  \vdots\\
 {\bf y}_{l, 0}
\end{array}\right]\nonumber\\
&=: & \sum_{l=k}^\infty {\bf C}_{k,l} {\bf z}_l \ {\rm with \ the \ initial} \ {\bf z}_k(0)={\bf z}_k^0, 
\end{eqnarray}
where 
\begin{equation} \label{yalpham.eq12+}
{\bf z}_k=\begin{bmatrix}
{\bf y}_{0, k}\\ {\bf y}_{1, k-1}\\ \vdots\\ {\bf y}_{k-1, 1}\\ {\bf y}_{k, 0}\end{bmatrix}=
\begin{bmatrix}
x_{d+1}^k \\   x_{d+1}^{k-1} {\bf y}_1\\ \vdots\\  x_{d+1} {\bf y}_{k-1}\\ {\bf y}_k\end{bmatrix}
\ \ {\rm and} \ \  {\bf z}_k^0=\begin{bmatrix}
a^k \\   a^{k-1} {\bf y}_1^0\\ \vdots\\  a {\bf y}_{k-1}^0\\ {\bf y}_k^0\end{bmatrix} , \ k\ge 1.
\end{equation}
This  leads to the following linear dynamical system associated with the $\tilde {\mathcal G}$-equivariant homogeneous polynomials ${\bf y}_{\pmb \alpha, m}$ with ${\pmb \alpha}\in {\mathbb Z}_{+, k}^d/{\mathcal G}$ and $k+m\ge 1$:
\begin{equation}   
 \label{yalpham.eq13}
\dot {\bf  z}(t)={\bf  C}(t) {\bf z}(t) \ {\rm with \ the \ initial} \ {\bf z}(0)={\bf z}^0,
\end{equation}
where
\begin{equation}
 \label{yalpham.eq14} 
 {\bf z}=\begin{bmatrix}
 {\bf z}_1\\ {\bf z}_2\\ \vdots\\ {\bf z}_N\\ \vdots
\end{bmatrix}, \  {\bf z}^0=\begin{bmatrix}
 {\bf z}_1^0\\ {\bf z}_2^0\\ \vdots\\ {\bf z}_N^0\\ \vdots
\end{bmatrix}
\  \ {\rm and} \ \ 
\textbf{C}(t)=
\begin{bmatrix}
    \mathbf{C}_{1,1}(t) & \textbf{C}_{1,2}(t)  & \cdots& \textbf{C}_{1, N}(t)  & \dots\\
     &\textbf{C}_{2,2}(t)  & \dots
     &\textbf{C}_{2, N}(t)  & \dots\\    
        & & \ddots  &  \vdots & \ddots \\
        & && \textbf{C}_{N,N}(t) & \dots \\
      & & & & \ddots
\end{bmatrix}.
\end{equation}
We call the infinite-dimensional linear dynamical system  \eqref{yalpham.eq13}
(also its componentwise form \eqref{yalpham.eq12})  as
the {\em Carleman linearization} of  the ${\mathcal G}$-equivariant dynamical system \eqref{group.original.eq}. 
In comparison with the conventional Carleman linearization \eqref{yalpha.eq4}, the linear system arising from the proposed Carleman linearization \eqref{yalpham.eq13} is {\bf  homogeneous}, whereas the system obtained from the standard approach is nonhomogeneous. More importantly, the state matrix 
${\bf C}(t)$
 in the  formulation \eqref{yalpha.eq4} is {\bf block‑upper‑triangular}, while the corresponding state matrix  ${\bf A}(t)$ in the conventional Carleman linearization \eqref{yalpha.eq4} does not possess this property when the origin is not an equilibrium point.
 
 \begin{remark}
\label{aselection.rem} 
 {\rm 
 In the  Carleman linearization \eqref{yalpham.eq13}
 of  the ${\mathcal G}$-equivariant dynamical system \eqref{group.original.eq}, we introduce
a parameter $a$ rather than fixing the additional variable to the constant $1$. 
This feasibility  is essential for  the  fast  convergence of the finite‑section approximation to the  Carleman linearization.
In particular, we observe that choosing a large  absolute value of  $a$
 places the initial state of the dynamical system \eqref{newdynamical.def} far from the origin, whereas choosing   $a$ too small
leads to the governing function with a large gradient, cf. Lemma \ref{group.maintheoremanalytic.lem1}.
Our simulations indicates that a suitable choice of the parameter $a$
satisfies
\begin{equation}
 a= \max(\|{\bf x}_0\|_\infty,  R/e^2),\end{equation}
where  ${\bf x}_0$ is the initial of the  dynamical system \eqref{group.original.eq} and 
$R>0$ is the convergence radius of the governing vector ${\bf F}$ in Assumption \ref{group.assumption}, cf. \eqref{main.thm.eq2} for our requirement for the exponential convergence of the finite-section approximation. 
}\end{remark}

\section{Finite-section approximation and its exponential convergence}\label{finitesection.section}

In this section, we  explore the exponential convergence of the finite-section approximation 
\begin{equation}
\label{finitesection.def}
\Dot {\bf z}_N    :=     \frac{d}{dt} 
  \begin{bmatrix}
   {\bf z}_{1,N} \\ {\bf z}_{2,N} 
  \\ \vdots\\  {\bf z}_{N,N}
\end{bmatrix} =  
\begin{bmatrix}
    \mathbf{C}_{1,1} & \textbf{C}_{1,2}  & \cdots& \textbf{C}_{1, N} \\
     &\textbf{C}_{2,2}  & \dots
     &\textbf{C}_{2, N}  \\    
        & & \ddots  &  \vdots  \\
        & && \textbf{C}_{N,N}
\end{bmatrix}
\begin{bmatrix}
   {\bf z}_{1,N} \\ {\bf z}_{2,N}  \\\vdots\\ {\bf z}_{N,N}
\end{bmatrix}  =: {\mathbf C}_N {\bf z}_N
\end{equation}
to the Carleman linearization \eqref{yalpham.eq12}, where
the initial $\textbf{z}_{k,N}(0)={ \mathbf z}_k^0, 1\le k\le N$, and the state matrix
 ${\bf C}_N$  of  block size $N\ge 1$
are truncated from  the state matrix ${\bf C}$ in \eqref{yalpham.eq14}.

We remark that due to the block-upper-triangular property of the truncated state matrix, 
we can solve the dynamical system backward:
\begin{equation}  \label{group.finitesection.eq2}
\dot {\bf z}_{N, N}(t)= {\bf C}_{N, N}(t) {\bf z}_{N, N}(t) \ {\rm with}\ {\bf z}_{N, N}(0)= {\bf z}_N^0,
\end{equation}
and inductively 
\begin{equation}  \label{group.finitesection.eq3}
 \dot {\bf z}_{k, N}(t)= {\bf C}_{k, k}(t) {\bf z}_{k, N}(t)+\sum_{l=k+1}^N {\bf C}_{k, l}(t) {\bf z}_{l, N}(t) \ {\rm with}\ {\bf z}_{k, N}(0)= {\bf z}_k^0
\end{equation}
for $k=N-1, \ldots, 1$.
Write 
\begin{equation} \label{group.finitesection.eq4}
{\bf z}_{k, N}=[ {\bf y}_{0, k, N}^\top, {\bf y}_{1, k-1, N}^\top, \ldots, {\bf y}_{k, 0, N}^\top]^\top.\end{equation} 
We further observe that, owing to the block lower-triangular structure of the matrices $\mathbf{C}_{k,k}$, $1 \leq k \leq N$, the dynamical systems \eqref{group.finitesection.eq2} and \eqref{group.finitesection.eq3} can be further decomposed into the following recursive systems of significantly smaller dimensions:
\begin{equation} \label{group.finitesection.eq5} {\bf y}_{0, k,N}(t)={\bf y}_{0,k}(t)=a^k, \ \ 1\le k\le N,\end{equation}
and then we can solve 
${\bf y}_{l, k-l, N}, l=1, \ldots, k$ inductively,
\begin{equation} \label{group.finitesection.eq6}\dot {\bf y}_{l,k-l, N}(t)=a^{-1} {\bf A}_{l, l-1} (t) {\bf y}_{l-1, k-l+1, N}(t)+ \sum_{l'=l}^{N-l} {\bf A}_{l, l'} (t) {\bf y}_{l', k-l, N}(t).
\end{equation}

In this section, we show that, for any fixed $k \geq 1$, ${\bf z}_{k,N}(t)$ converges exponentially to ${\bf z}_k(t)$ in \eqref{yalpham.eq12+} over a finite time range; see
 Section~\ref{proof.section} for the detailed proof.

\begin{theorem}\label{main.thm}
Consider the ${\mathcal G}$-equivariant dynamical system \eqref{group.original.eq}
such that  its governing function $\F$ has the Maclaurin expansion in \eqref{group.mac.coeffs} and
    satisfies Assumption \ref{group.assumption},
and  its initial $\x(0)=\x_0$  satisfies 
 \begin{equation} \label{main.thm.eq1}
\|\x_0\|_{\infty}<R/e,
 \end{equation}
 where $R$ is the constant in Assumption \ref{group.assumption}.  
Take a positive number $a$ satisfying 
\begin{equation}\label{main.thm.eq2} \|\x_0\|_{\infty}\le a<R/e, \end{equation}
and let ${\mathbf z}_k(t), k\ge 1$, 
and
 ${\bf z}_{k, N}(t), 1\le k\le N$, be  the $k$-th block in  the Carleman linearization \eqref{yalpham.eq13}  of the ${\mathcal G}$-equivariant dynamical system \eqref{group.original.eq},
 and
  in   its  finite-section approximation \eqref{finitesection.def}
 respectively. 
Set
 \begin{equation} \label{main.them.eq3}
M_0(t)= \max\Big\{ a , \big(\|{\bf x}_0\|_\infty+ D_0 t\big)
   \exp\Big(\frac{D_1 (e-1)+D_2}{ (e-1) R}t \Big)
   \Big\},\end{equation}
   and select $T^*>0$
   such that 
 \begin{equation} \label{main.thm.eq4}
M_0(T^*) \exp\Big( \max\Big(\frac{D_2}{R}, \frac{D_1}{R}+\frac{D_0}{a}\Big)
T^*\Big) \le \frac{R}{e},
\end{equation}
where $D_0, D_1, D_2$ are the constants in Assumption \ref{group.assumption}.
Then 
    \begin{equation}  \label {main.thm.eq5}
 \|{\bf z}_{k,N}(t)- {\bf z}_k(t)\|_{\infty}
 \le  \frac{  k R^k M_0(t)^{N}  N^{N-k-1}    } {(e-1)   (N-k)! R^N} \exp\Big( N \max\Big(\frac{D_2}{R}, \frac{D_1}{R}+\frac{D_0}{a}\Big) t\Big),
   \end{equation} 
 hold for all $1\le k\le N$ and $0\le t\le T^*$.   
\end{theorem}

For the case that the ${\mathcal G}$-equivariant dynamical system
\eqref{group.original.eq} has 
the origin as its equilibrium point, i.e., $D_0=0$,
we may take $a=\|{\bf x}_0\|_\infty$. 
With the above selection of the parameter $a$, we apply  Theorem \ref{main.thm} and obtain the following  result on the exponential convergence of the finite-section approximation to the proposed Carleman linearization.

\begin{corollary}\label{main.cor1}
Consider the ${\mathcal G}$-equivariant dynamical system \eqref{group.original.eq} 
such that  its governing function $\F$ has the Maclaurin expansion in \eqref{group.mac.coeffs} and
    satisfies \eqref{group.equilibrium.eq1} and Assumption \ref{group.assumption},
and  its initial $\x(0)=\x_0$  satisfies \eqref{main.thm.eq1}.
Let ${\mathbf z}_k(t), k\ge 1$, 
and
 ${\bf z}_{k, N}(t), 1\le k\le N$, be $k$-th block in  \eqref{yalpham.eq13}
 and
   \eqref{finitesection.def}
 respectively, where we set $a=\|{\bf x}_0\|_\infty$.
 Define  
\begin{equation}   \label {main.cor1/eq1}
T^*_1= \frac{(e-1)R}
{D_2+(e-1) (D_1+\max(D_1, D_2))} \ln \frac{R}{e \|{\bf x}_0\|_\infty}.
\end{equation}
Then 
    \begin{eqnarray}  \label {main.cor1.eq2}
 \|{\bf z}_{k,N}(t)- {\bf z}_k(t)\|_{\infty}
  & \le &   \frac{  k R^k  N^{N-k-1}    } {(e-1)   (N-k)!}
 \Big(\frac{\|{\bf x}_0\|_\infty}{R}\Big)^N
 \nonumber\\
 & & \times \exp\Big( 
\frac{D_2+(e-1) (D_1+\max(D_1, D_2))}
{(e-1)R} N t
\Big)
   \end{eqnarray}
 hold for all $0\le t\le T_1^*$.  \end{corollary}

Write ${\bf z}_{1,N}=[a,{\bf y}_{1,0,N}^{\top}]^{\top}$. In \cite[Theorem~3.2]{Amini2022}, it is shown that ${\bf y}_{1,0,N}$ converges exponentially to the state vector ${\bf x}$ of the dynamical system \eqref{group.original.eq} over a finite time horizon in the special case that $D_0=0$, ${\mathcal G}$ is the trivial group consisting solely of the identity element, and the constants $D_1$ and $D_2$ are replaced by their maximum $\max\{D_1,D_2\}$. Compared with \cite[Theorem~3.2]{Amini2022}, Corollary~\ref{main.cor1} extends this convergence result to the ${\mathcal G}$-equivariant setting, achieves a sharper exponential convergence rate, and establishes uniform convergence for all blocks ${\bf z}_{k,N}$, $1 \leq k \leq N$, rather than only for the first block ${\bf z}_{1,N}$.

 \smallskip

For the dynamical system \eqref{group.original.eq} with zero initial, i.e., ${\bf x}_0={\bf 0}$, the origin is an equilibrium point when $D_0=0$. In this case, one may verify that the Carleman linearization coincides with its finite‑section approximation, since both systems admit the zero solution.
For the case that $D_0 \neq 0$ and ${\bf x}_0={\bf 0}$, corresponding to the  second-type Carleman linearization, we may choose $a=R/e^2$. As a direct consequence of Theorem~\ref{main.thm}, we obtain the following error estimate for the finite-section approximation.

\begin{corollary}\label{main.cor2}
Consider the ${\mathcal G}$-equivariant dynamical system \eqref{group.original.eq}  with zero initial and
  the Maclaurin  coefficients of 
its governing function $\F$ 
satisfying  Assumption \ref{group.assumption}.
Let ${\mathbf z}_k(t), k\ge 1$, 
and
 ${\bf z}_{k, N}(t), 1\le k\le N$, be $k$-th block in  \eqref{yalpham.eq13}
 and
 \eqref{finitesection.def}
 respectively, where we set $a=R/e^2$.
 Define  
\begin{equation}   \label {main.cor2.eq1}
T^*_2= \frac{R}{D_1+\max(D_2, D_1+D_0e^2)+D_2/(e-1)}.
\end{equation}
Then 
    \begin{eqnarray}  \label {main.cor2.eq2}
 \|{\bf z}_{k,N}(t)- {\bf z}_k(t)\|_{\infty}
  & \le &   \frac{  k R^k  N^{N-k-1}    } {(e-1)   (N-k)!}
e^{-N}\nonumber\\
& & \times \exp\Big( \frac{(D_1+\max(D_2, D_1+D_0e^2))(e-1)+D_2} { (e-1)R} Nt
\Big)
   \end{eqnarray}
   hold for all $0\le t\le T_2^*$.
   \end{corollary}

   We remark that, with the selection ${\bf x}_0=0$ and $a=R/e^2$,  the time range $T_2^*$  satisfies 
\eqref{main.thm.eq4}
since
$$ a \exp\Big( \max\Big(\frac{D_2}{R}, \frac{D_1}{R}+\frac{D_0}{a}\Big)
T^*_2\Big)\le  \frac{R}{e},
$$
and
\begin{eqnarray*}
 &  & \Big(\|{\bf x}_0\|_\infty+ D_0 u\Big)
   \exp\Big(\frac{D_1 (e-1)+D_2}{ (e-1) R}T^* + \max\Big(\frac{D_2}{R}, \frac{D_1}{R}+\frac{D_0}{a}\Big) T^*\Big) 
 \nonumber  \\
   & \le &  
   \frac{D_0Re}{D_1+\max(D_2, D_1+D_0e^2)+D_2/(e-1)}
   \le \frac{R}{e},
\end{eqnarray*}
while the estimate in \eqref{main.cor2.eq2} holds by 
Theorem \ref{main.thm} and the observation
$$M_0(t)\le \frac{R}{e^2}\exp\Big( \frac{D_1(e-1)+D_2}{(e-1)R} t\Big), \ \ 0\le t\le T_2^*.$$

\begin{remark}\label{main.rem}
{\rm  
For any fixed $k\ge 1$, we see from the  error estimate  \eqref{main.thm.eq5}
that
\begin{align}\label{convergence.eq1}
 \|{\bf z}_{k,N}(t)-{\bf z}_k(t) \|_{\infty}
 & \le   
  \frac{k R^k N^{N-1} }{ (e-1) N!} 
\Big(\frac{M_0(t)}{R}\Big)^N  \exp\Big( 
N \max\Big(\frac{D_2}{R}, \frac{D_1}{R}+\frac{D_0}{a}\Big)N  t\Big)\nonumber \\
 & \le  
   \frac{R^k  }{ \sqrt{2\pi N} (e-1) } 
   \Big(\frac{e M_0(t)}{R}\Big)^N  \exp\Big( 
N \max\Big(\frac{D_2}{R}, \frac{D_1}{R}+\frac{D_0}{a}\Big)N  t\Big)
 \end{align}
hold for all $0\le t< T^*$ and $N\ge k$,  where the Stirling formula $N!\ge \sqrt{2\pi} N^{N+1/2} e^{-N}$
is used to obtain the last inequality.
This shows that  for any fixed $k\ge 1$,
the $k$-th block ${\bf z}_{k,N}$ in the finite-section approach
converges to ${\bf z}_k(t)$ exponentially as $N\to \infty$, and the  convergent rate on the time range $0\le t<T^*$ is given by
\begin{equation}\label{rate.def}  r(t)= 
   \frac{e M_0(t)}{R}  \exp\Big( 
 \max\Big(\frac{D_2}{R}, \frac{D_1}{R}+\frac{D_0}{a}\Big) t\Big)<1.\end{equation}
 Let ${\bf y}_{k, m, N}, N\ge k+m\ge k\ge 1,$ be as in \eqref{group.finitesection.eq4}.
We observe 
from \eqref{convergence.eq1}  that $a^{-m} {\bf y}_{k, m, N}(t)$ provide good approximation to ${\bf y}_k$:    
\begin{equation} \label{convergence.eq2}
\| a^{-m} {\bf y}_{k, m, N}(t)-  {\bf y}_{k}(t)\|_\infty\le 
\frac{ R^{k+m} a^{-m}  }{ \sqrt{2\pi N} (e-1) }  (r(t))^N 
\end{equation}
for all $N\ge k+m\ge k\ge 1$ and $0\le t<T^*$.
From the procedure \eqref{group.finitesection.eq2} and \eqref{group.finitesection.eq3} for solving the finite‑section approximation \eqref{finitesection.def} of the proposed Carleman linearization \eqref{yalpham.eq13}, the quantities 
${\bf y}_{k,m, N}(t), m=N-k, \ldots, 0$
 are obtained inductively. Thus for fixed truncation order $N$ of finite-section approximation, we may consider 
 $a^{-m}{\bf y}_{k,m, N}(t), 0\le m\le N-k$,
as the  $(N-k-m+1)$-th approximation to the ${\mathcal G}$-invariant homogeneous polynomial ${\bf y}_k$, 
with   
${\bf y}_{k,0, N}(t)$
 serving as the {\bf final} approximation of the proposed finite-section approximation \eqref{finitesection.def}. Moreover, this final approximation satisfies the error bound
  estimate: 
 \begin{equation} \label{convergence.eq3}\|  y_{\pmb \alpha, 0, N}(t)-  y_{\pmb \alpha}(t)\|_\infty\le 
\frac{R^{k}  }{ \sqrt{2\pi N} (e-1) }  (r(t))^N  \ {\rm for \ all}\ 0\le t\le T^*\ {\rm and} \ 1\le k\le N,
\end{equation}
where we write ${\bf y}_{k,0, N}:=[y_{\pmb \alpha, 0, N}]_{\pmb \alpha\in  {\mathbb Z}^d_{+, k}/{\mathcal G}}, 1\le k\le N$, and the convergence rate $r(t)$ is given in \eqref{rate.def}.
 We remark that when $R>1$, the dominance constant $(e-1)^{-1}(2\pi N)^{-1/2}R^k$ grows exponentially with $k$ and therefore increases for large $k$.
} \end{remark}

\section{Numerical demonstrations} \label{simulation.section}

The Lorenz-96 system \eqref{Lorenz96.def} was originally proposed 
as a conceptual surrogate for atmospheric circulation, which is equivariant under cyclic permutations of the variables \cite{Lorenz1996}. Despite its simple structure, the Lorenz-96 system exhibits rich long-term dynamics, including traveling waves, intermittent bursts, and chaotic oscillations that depend sensitively on the  external  force value $F$ \cite{Karimi2010, Liu2025, Ott2004, Wilk2005}. Although the classical Lorenz-96 model is most commonly studied with $d\ge 40$ variables, lower-dimensional versions have also been widely used as effective testbeds for investigating nonlinear dynamical behavior.
In this section, we focus on the four-dimensional Lorenz-96 system 
and we investigate the short-term approximation performance of its classical Carleman linearization and  group Carleman linearization, with the aim of comparing their accuracy, computational efficiency, and associated costs.

\begin{figure}[t] 
    \centering
    \setlength{\tabcolsep}{2pt} 
    \renewcommand{\arraystretch}{1.1} 

        \includegraphics[width=4.8cm,height=3.8cm]{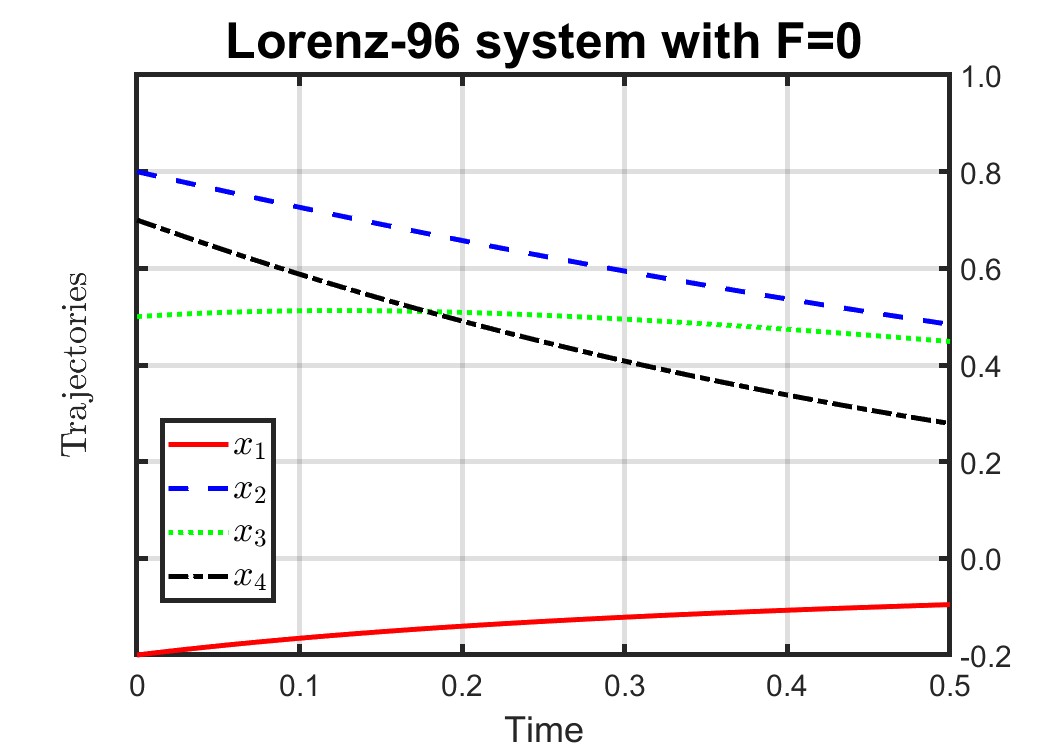}    
         \includegraphics[width=4.8cm,height=3.8cm]{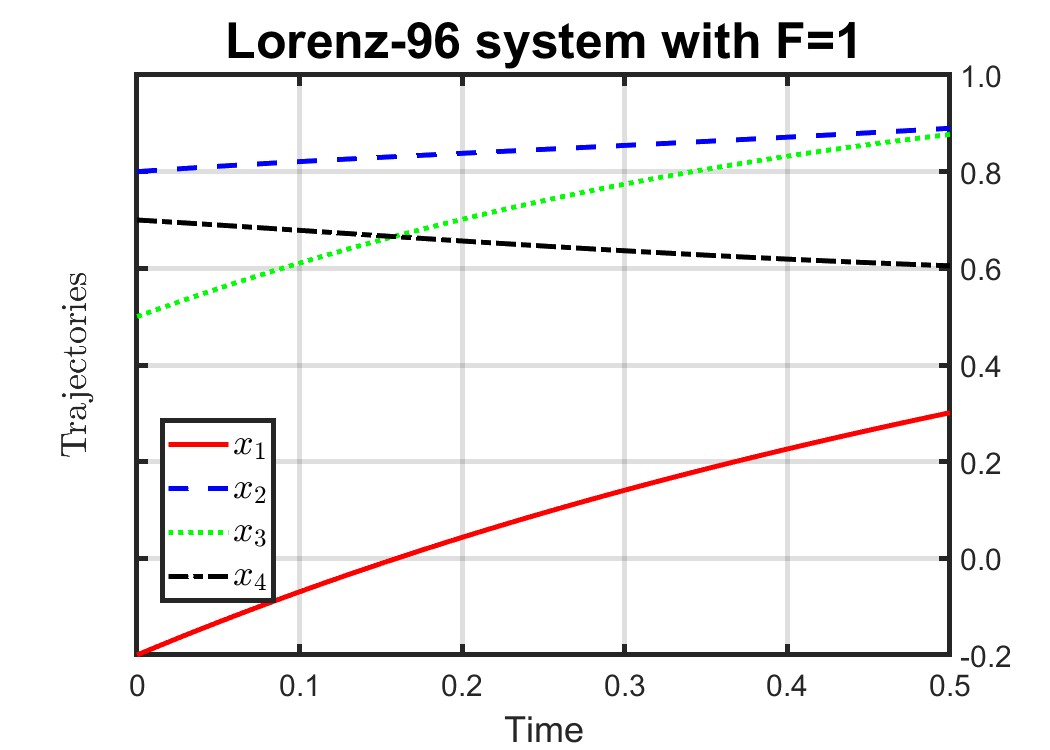}    
%
\caption{Trajectories  \(x_{1}(t)\) (red), \(x_{2}(t)\) (blue), \(x_{3}(t)\) (green) and \(x_{4}(t)\) (purple), $0\le t\le 1/2$  of the  four-dimensional Lorenz--96 dynamical system, where the initial is $ [x_1(0),x_2(0),x_3(0),x_4(0)] = [-0.2,\;0.8,\;0.5,\;0.7]$,  and 
the forcing parameter is \(F=0\) (left) and \(F=1\) (right).  The trajectories $x_3(t)$ and $x_4(t)$ intersect at time $t=0.1783$ for $F=0$ (left) and $t=0.1580$ for $F=1$ (right).}
\label{lorenz96.figure}
\end{figure}

Take ${\bf x}=[x_1, x_2, x_3, x_4]^\top$ and reformulate
four-dimensional Lorenz-96 system 
in the following  formulation: 
\begin{eqnarray}\label{Lorenz96d4.def2}
\dot {\bf x}
& = & 
\left[\begin{array}{c} F\\ F\\ F\\ F\end{array}\right]-
\left[\begin{array}{c} 1\\ 0\\ 0\\ 0\end{array}\right] x_1- \left[\begin{array}{c} 0\\ 1\\ 0\\ 0\end{array}\right] x_2-
\left[\begin{array}{c} 0\\ 0\\ 1\\ 0\end{array}\right] x_3-\left[\begin{array}{c} 0\\ 0\\ 0\\ 1\end{array}\right] x_4 - \left[\begin{array}{c} 0\\ 0\\ 1\\ 0\end{array}\right] x_1x_2\nonumber\\
& & +
  \left[\begin{array}{c} 0\\ 1\\ 0\\ 1\end{array}\right] x_1x_3
  -  \left[\begin{array}{c} 0\\ 1\\ 0\\ 0\end{array}\right] x_1x_4-
    \left[\begin{array}{c} 0\\ 0\\ 0\\ 1\end{array}\right] x_2x_3 +
        \left[\begin{array}{c} 1\\ 0\\ 1\\ 0\end{array}\right] x_2x_4
    -\left[\begin{array}{c} 1\\ 0\\ 0\\ 0\end{array}\right] x_3x_4\nonumber\\
    &=:&
 {\bf F}_0 +\sum_{k=1}^2\sum_{{\pmb \alpha}\in {\mathbb Z}_{k,+}^4} {\bf  F}_{\pmb \alpha} {\bf x}^{\pmb \alpha}.
\end{eqnarray}
Shown in  Figure~\ref{lorenz96.figure} are the trajectories of the four-dimensional Lorenz–96 dynamical system with the force parameter $F=0, 1$.

For the Lorenz-96 system  \eqref{Lorenz96d4.def2}, 
its  Carleman linearization \eqref{yalpha.eq4} associated with trivial permutation group ${\mathcal G}$  
(i.e., the group contains solely the identity ${\bf I}$)
and the corresponding finite-section approximation of order $N$ are given by 
\begin{equation}\label{Lorenztrival.eq1}
{\bf y}_{I; k}= {\bf A}_{I; k,k-1} {\bf y}_{I, k-1}(t)+ \sum_{l=k}^{k+1} {\bf A}_{I; k, l} {\bf y}_{I; l}(t) \ \  {\rm with \ the \ initial} \ {\bf y}_{I; k}(0)= {\bf y}_{I; k}^0
\end{equation}
for $k\ge 1$,
and 
\begin{equation} \label {Lorenztrival.eq2}
{\bf y}_{I; k, N}= {\bf A}_{I; k,k-1} {\bf y}_{I, k-1, N}(t)+ \sum_{l=k}^{\min (k+1, N)} {\bf A}_{I; k, l} {\bf y}_{I; l}(t) \ \  {\rm with \ the \ initial} \ {\bf y}_{I; k, N}(0)= {\bf y}_{I; k, N}^0,
\end{equation}
for $1\le k\le N$ 
respectively,  where we set ${\bf y}_{I; 0}=1$,   $\y_{I; k}^0=[{\bf x}_0^{\pmb\alpha}]_{\pmb\alpha\in \Z_{+, k}^4}$, and
$${\bf A}_{I; k,l}= \left [
\sum_{p=1}^4
     \langle {\pmb \alpha}, {\bf e}_p\rangle \langle 
      \F_{\pmb\beta-{\pmb \alpha}+{\bf e}_p}(t), {\bf e}_p\rangle
      \right ]_{\pmb\alpha\in \Z_{+,k}^4, \pmb\beta\in \Z_{+,l}^4}
      \ \ l\ge k-1\ge 0. $$ 
            The finite-section Carleman system  \eqref{Lorenztrival.eq2}
      of the 
      Lorenz-96 system has  dimension  ${{N+4}\choose{N}} -1 \approx \frac{N^4}{24}, N\ge 1$, see the top row of Table \ref{finitesectiondimension.table} for   dimensions of the finite-section Carleman system  \eqref{Lorenztrival.eq2}
      for $1\le N\le 10$.

\begin{table} [t] 
\centering
\caption{Dimension of the truncated 
classical Carleman (CC) system \eqref{Lorenztrival.eq2},
the truncated  extended classical Carleman (ECC) system  \eqref{Lorenztrival.eq5},
the truncated  group Carleman  (GC) system \eqref{Lorenztrival.eq7} and the truncated  extended group Carleman (EGC) system  \eqref{Lorenztrival.eq15} for  the four-dimensional Lorenz-96 model \eqref{Lorenz96d4.def2}.
} 
\begin{tabular} {|c|c|c|c|c|c|c|c|c|c|c|}
\hline
{\rm  Order $N$ }  & 1 &  2 &  3
& 4 &  5 & 6 & 7 & 8 & 9 & 10 \\
\hline
CC \eqref{Lorenztrival.eq2}
&   4  &           14 &           34  &         69  &         125 &          209  &         329  &         494 & 
        714       &  1000
 \\
\hline
ECC \eqref{Lorenztrival.eq5} & 
           5     &      20   &          55    &      125  &          251    &      461  &         791    &     1286
           &   2001  &         3002
 \\
\hline
GC \eqref{Lorenztrival.eq7}  & 1   &   4  &      9  &    19  &     33 &     55 &     85  &  128  &   183  &    256
  \\
\hline
EGC  \eqref{Lorenztrival.eq15} & 2   &   7 &     17   &  37  &    71  &   127  &    213   & 342  &    526  &    783
 \\
\hline
\end{tabular}
\label{finitesectiondimension.table}
\end{table}

\begin{figure}[t] 
    \centering
    \setlength{\tabcolsep}{2pt} 
    \renewcommand{\arraystretch}{1.1} 
        \includegraphics[width=4.8cm,height=3.8cm]
        {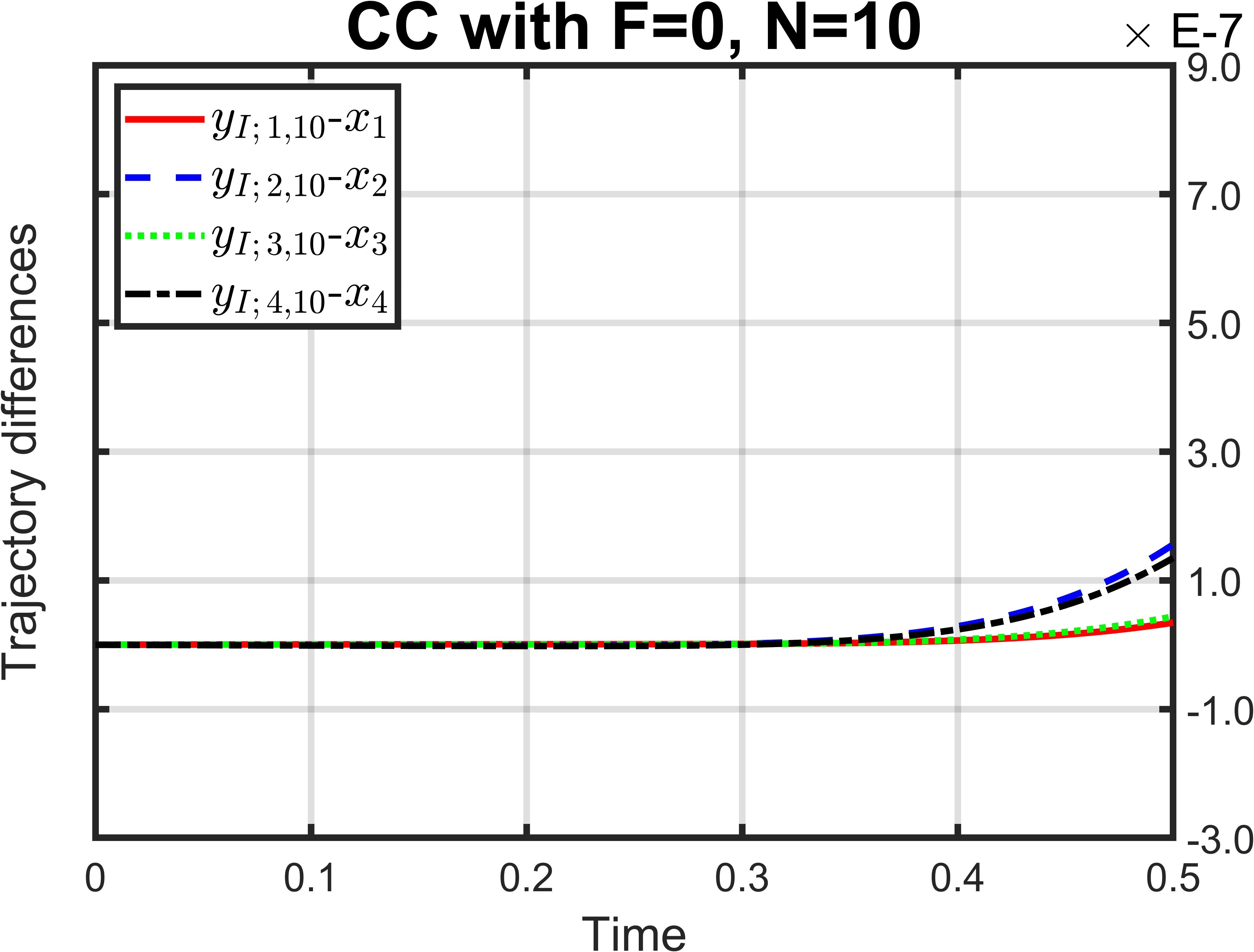}        
        \includegraphics[width=4.8cm,height=3.8cm]
        {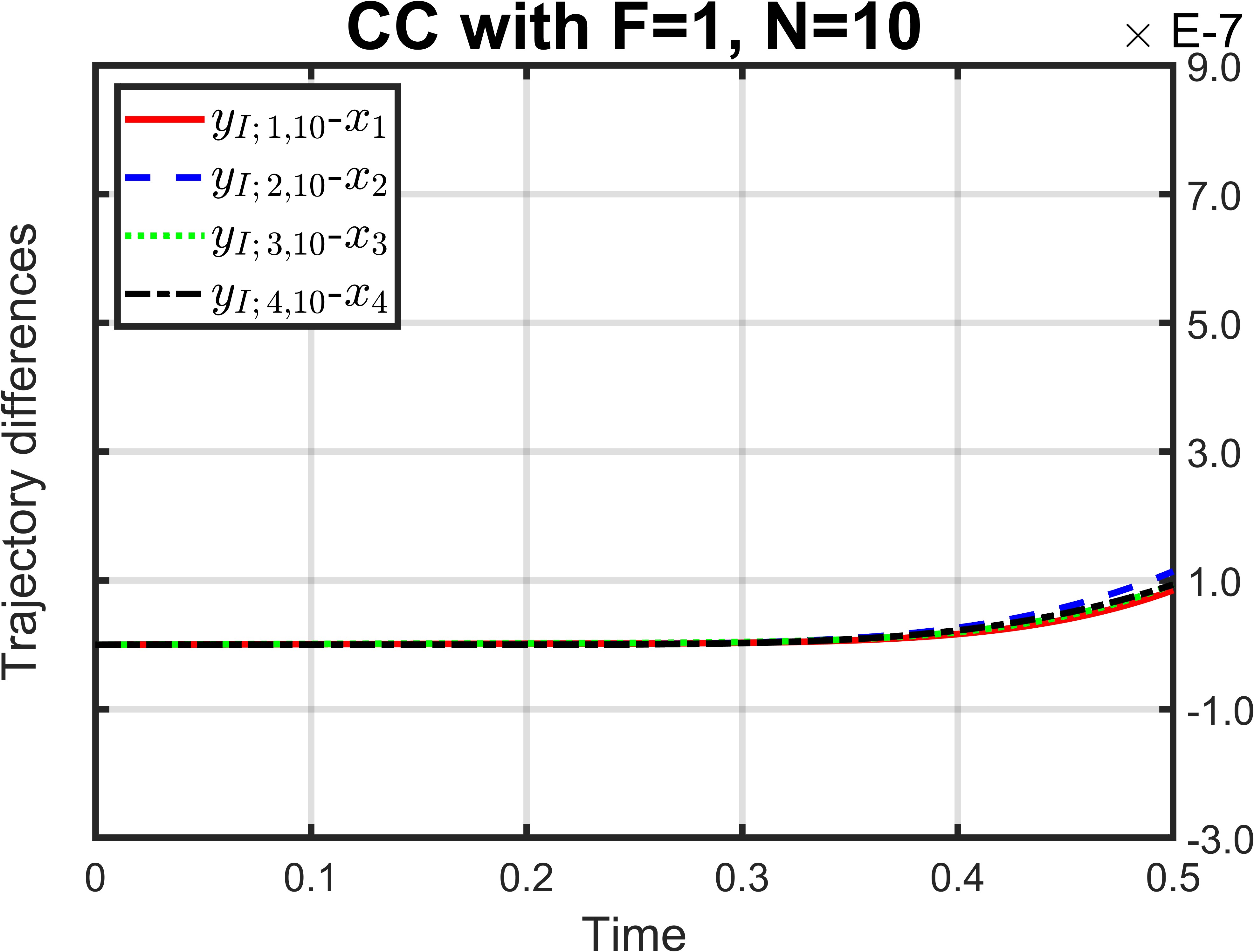}
           \includegraphics[width=4.8cm,height=3.8cm]
{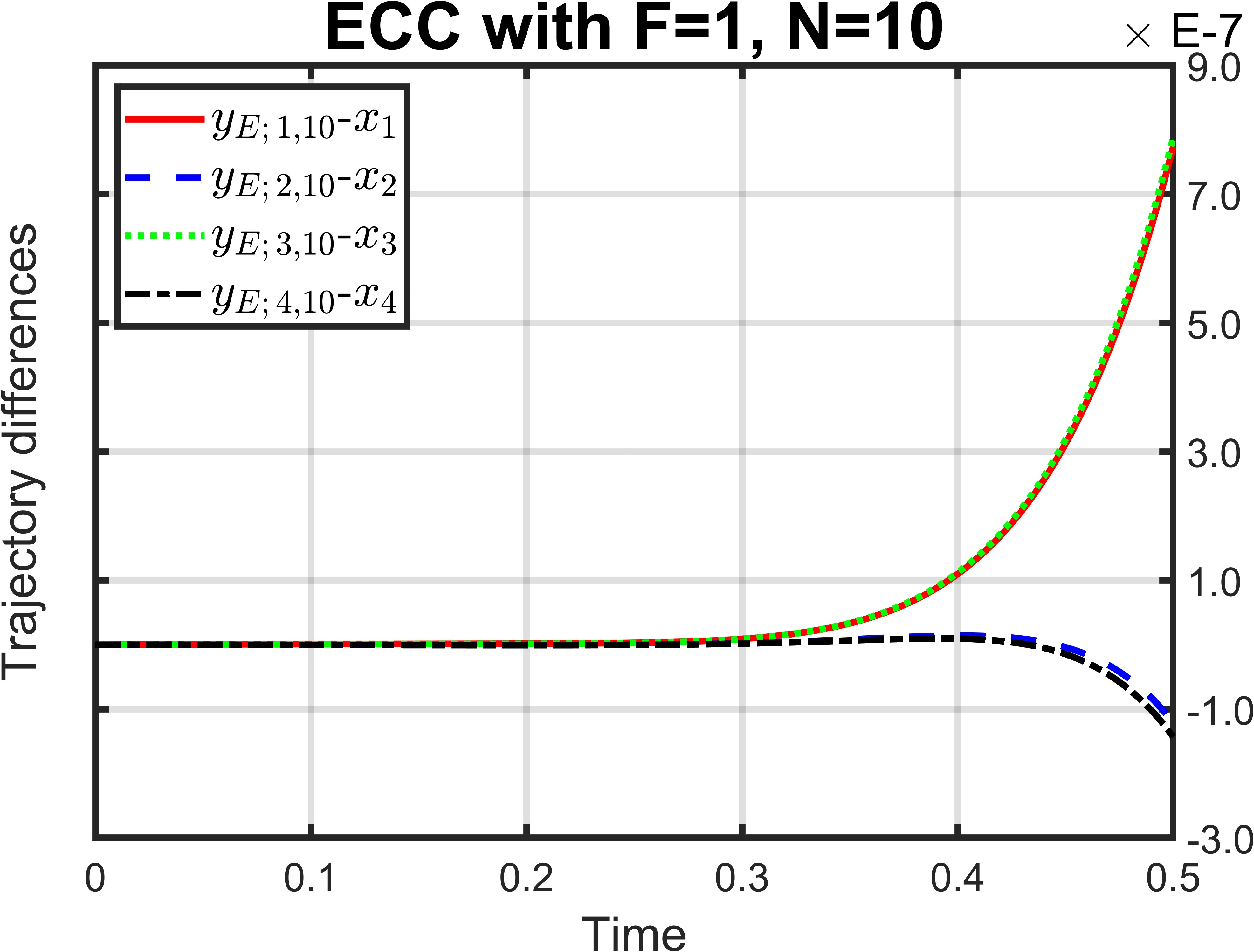}    
                  \caption{
Left and middle: Differences between the Lorenz--96 trajectories \(x_p(t)\) and the corresponding trajectories \(y_{I,p,N}(t)\), \(1 \le p \le 4\), in the first block of the truncated classical Carleman (CC) approximation \eqref{Lorenztrival.eq2}, 
 where  we write ${\bf y}_{I,1,N}=[y_{I, 1, N}, \ldots, y_{I, 4, N}]^\top $.
Right: Differences between the Lorenz--96 trajectories \(x_p(t)\) and the corresponding trajectories \(y_{E; p,N}(t)\), \(1 \le p \le 4\), in the first block \({\bf y}_{E;1,0,N}\) of 
the truncated extended classical Carleman approximation (ECC).
In this figure, we select $N=10$ as the truncation order, take  $[x_1(0),x_2(0),x_3(0),x_4(0)] = [-0.2,\;0.8,\;0.5,\;0.7]$ as initial, and 
choose $F=0$ (left) and $F=1$ (middle and right).
}
\label{classicalcarleman.figure}
\end{figure}

Our numerical simulations indicate that, for every $k \geq 1$, the sequence $\mathbf{y}_{I:k,N}$, $N \geq k$, converges exponentially to 
$[\mathbf{x}^{\boldsymbol{\alpha}}]_{\boldsymbol{\alpha}\in\mathbb{Z}_{+,k}^{4}}$  over a finite time interval.
Shown on the left and middle panels of Figure~\ref{classicalcarleman.figure} are the approximation errors of trajectories $y_{I;p,N}(t)-x_p(t)$, $1\le p\le 4$, over the time interval $0 \leq t \leq 1/2$
for $k=1$ and $N=10$, where the maximum absolute approximation errors of the trajectories by the truncated Carleman linearization \eqref{Lorenztrival.eq2}
over $[0, {1}/{2}]$ are $1.5597\times 10^{-7}$
for $F=0$, and 
$1.1400\times 10^{-7}$ 
for $F=1$ respectively.

For the Lorenz-96 system \eqref{Lorenz96d4.def2},   we set  $\tilde {\bf x}=[x_1, x_2, x_3, x_4, x_5]^\top$ and define the novel Lorenz-96 system  for the extended state $\tilde {\bf x}$ as follows:
\begin{equation}  \label {Lorenztrival.eq3}
{\dot{\tilde {\bf x}}}=
\left[\begin{array}{c} {{\bf F}_0} \\ 0\end{array}\right] x_5 +\sum_{k=1}^2\sum_{{\pmb \alpha}\in {\mathbb Z}_{k,+}^4} \left[\begin{array}{c} {\bf  F}_{\pmb \alpha} \\
0\end{array}\right]{\bf x}^{\pmb \alpha} \ {\rm with \ the \ initial}
\ \tilde {\bf x}(0)= \tilde {\bf x}_0:=\left[\begin{array}{c} {\bf x}_0\\ 1\end{array}\right].
\end{equation}
Then  
its
 Carleman linearization \eqref{yalpha.eq4} associated with   trivial permutation group ${\mathcal G}$ 
and the corresponding finite-section approximation of order $N$ are given by 
\begin{eqnarray}  \label {Lorenztrival.eq4}
\dot {\bf z}_{E; k} & = & 
\left [\begin{array}{c}
\dot {\bf y}_{E; 0, k}  \\
\dot {\bf y}_{E; 1, k-1}\\
  \vdots\\
 \dot {\bf y}_{E; k, 0}
\end{array}\right]=
\left [\begin{array}{ccccc}
{\bf 0} &  \\
 {\bf A}_{I; 1, 0} & {\bf A}_{I; 1, 1}\\
 & \ddots & \ddots\\
 & &  {\bf A}_{I; k, k-1} & {\bf A}_{I; k, k}
\end{array}\right]
\left [\begin{array}{c}
 {\bf y}_{E; 0, k}  \\
 {\bf y}_{E; 1, k-1}\\
  \vdots\\
 {\bf y}_{E; k, 0}
\end{array}\right]\nonumber\\
& & +  \left [\begin{array}{cccccc}
 {\bf 0} & {\bf 0} &  \\
 & & {\bf A}_{I; 1, 2}\\
& & &  & \ddots\\
&   & &  & &   {\bf A}_{I; k, k+1}
\end{array}\right]
\left [\begin{array}{c}
{\bf y}_{E; 0, k+1}\\
{\bf y}_{E; 1, k}\\
 {\bf y}_{E; 2, k-1}\\
  \vdots\\
 {\bf y}_{E; k+1, 0}
\end{array}\right]\nonumber\\
& =: &  {\bf C}_{I; k,k} {\bf z}_{E; k}+ 
{\bf C}_{I; k,k+1} {\bf z}_{E; k+1}
\ \ {\rm with\  the\  initial} \   {\bf z}_{E; k}(0)={\bf z}_{E; k}^0,
\end{eqnarray}
for $k\ge 1$,
and 
\begin{eqnarray}  \label {Lorenztrival.eq5}
\left\{\begin{array}{l}
\dot {\bf z}_{E; k, N} =
 {\bf C}_{I; k,k} {\bf z}_{E; k, N}+ 
{\bf C}_{I; k,k+1} {\bf z}_{E; k+1, N}, \ 1\le k\le N-1,\\
\dot {\bf z}_{E; N, N}  =  
 {\bf C}_{I; N,N} {\bf z}_{E; N, N}
 \end{array}\right. 
 \end{eqnarray}
with  the initials  
 ${\bf z}_{E; k, N}(0)={\bf z}_{E; k}^0, 1\le k\le N$,
 where
\begin{equation*}
{\bf z}_{E; k}=\begin{bmatrix}
{\bf y}_{E; 0, k}\\ {\bf y}_{E; 1, k-1}\\ \vdots\\ {\bf y}_{E; k-1, 1}\\ {\bf y}_{E; k, 0}\end{bmatrix}=
\begin{bmatrix}
x_{d+1}^k \\   x_{d+1}^{k-1} {\bf y}_{I; 1}\\ \vdots\\  x_{d+1} {\bf y}_{I; k-1}\\ {\bf y}_{I; k}\end{bmatrix}, \ \ {\bf z}_{E; k}^0=\begin{bmatrix}
1 \\   {\bf y}_{I; 1}^0\\ \vdots\\   {\bf y}_{I;k-1}^0\\ {\bf y}_{I; k}^0\end{bmatrix} \ \ {\rm and}\ 
\  {\bf z}_{E; k, N} = 
\left [\begin{array}{c}
 {\bf y}_{E; 0, k, N}  \\
 {\bf y}_{E; 1, k-1, N}\\
  \vdots\\
{\bf y}_{E; k, 0, N}
\end{array}\right].
\end{equation*}
The extended finite-section Carleman system \eqref{Lorenztrival.eq5}
for the Lorenz--96 model has dimension
$ \binom{N+5}{N}-1 \;\approx\; \frac{N^{5}}{120},  N\ge 1$,
see the second row of Table~\ref{finitesectiondimension.table}.  
This dimension is {\bf much  larger} than that of the  finite-section 
Carleman system \eqref{Lorenztrival.eq5}, however due to the upper-triangular block structure of the state matrix in  \eqref{Lorenztrival.eq5} and the lower-traingular structure for the diagonal block, the system can be decomposed into a family of 
dynamical subsystems of dimension $
\binom{k+4}{k}\approx \frac{ k^4}{24},  1\le k\le N$, and  each of these can be further decomposed into a family of dynamical 
systems of dimension $\binom{l+3}{l}\approx \frac{l^3}{6},  1\le l\le k$,
which is {\bf significantly smaller} than the dimension of the classical 
finite-section Carleman system \eqref{Lorenztrival.eq2}.

Write 
${\bf y}_{E; k, 0, N}=[y_{\pmb \alpha, N}]_{\pmb \alpha\in {\mathbb Z}_{+, k}^4}$.
 Then it follows from  \eqref{convergence.eq3}  that for every $k\ge 1$, 
 the sequence $y_{\pmb \alpha, N}, {\pmb \alpha}\in {\mathbb Z}_{+, k}^4, N\ge k$, converges to ${\bf x}^{\pmb \alpha}$ exponentially  in a  time range.
 Shown in the right plots of Figure~\ref{classicalcarleman.figure} for the approximation error between $y_{{\pmb \alpha}, N}$ and ${\bf x}^{\pmb \alpha}, {\pmb \alpha}\in {\mathbb Z}_{+, 1}^4$ 
 over the time range $0\le t\le 1/2$  with $[{\pmb \alpha}]=1, N=10$
and $F=1$, where the maximum absolute  approximation error   over $[0, {1}/{2}]$ is
$7.7386\times 10^{-7}$
for $F=1$ (right).
  Compared with the finite-section approximation of the classical Carleman linearization shown in the left and middle panels of Figure~\ref{classicalcarleman.figure}, the proposed extended Carleman linearization achieves a weak but comparable level of approximation accuracy. 
  However, unlike the classical formulation, the extended Carleman framework admits a rigorous mathematical {\bf guarantee} of exponential convergence; see Theorem~\ref{main.thm}, corresponding to the choice of the trivial group, or equivalently to disregarding the equivalence of the Lorenz--96 system under the cyclic group action.
  Since the extended Carleman linearization reduces to the classical Carleman linearization when $F=0$, we plot the finite-section approximation error only for the case that $F=1$.

 \medskip

The four‑dimensional Lorenz-96 system \eqref{Lorenz96d4.def2}
is  equivariant under the variable permutation in  the cyclic group ${\mathcal C}_4$ generated by the cyclic permutation 
$x_1\rightarrow x_2\rightarrow x_3\rightarrow x_4\rightarrow x_1$. 
With the equivalence under cyclic permutation taken into consideration, 
and following \eqref{yalpha.eq3}, we see that the Carleman linearization of 
the Lorenz--96 system \eqref{Lorenz96d4.def2} and its corresponding 
finite-section approximation of order $N$ are given by
\begin{equation}\label{Lorenztrival.eq6}
\dot {\bf y}_{C; k}= {\bf A}_{C; k,k-1} {\bf y}_{C, k-1}(t)+ \sum_{l=k}^{k+1} {\bf A}_{C; k, l} {\bf y}_{C; l}(t) \ \  {\rm with } \ {\bf y}_{C; k}(0)= {\bf y}_{C; k}^0
\end{equation}
for $k\ge 1$,
and 
\begin{equation} \label {Lorenztrival.eq7}
{\bf y}_{C; k, N}= {\bf A}_{C; k,k-1} {\bf y}_{C, k-1, N}(t)+ \sum_{l=k}^{\min (k+1, N)} {\bf A}_{C; k, l} {\bf y}_{C; l, N}(t) \ \  {\rm with } \ {\bf y}_{C; k, N}(0)= {\bf y}_{C; k}^0,
\end{equation}
for $1\le k\le N$ 
respectively,  where we set ${\bf y}_{I; 0}=1$,   $\y_{C; k}^0=[{\bf x}_0^{\pmb\alpha}]_{\pmb\alpha\in \Z_{+, k}^4/{\mathcal C}_4}$, and
$${\bf A}_{C; k,l}= \Bigg [ \sum_{\pmb \gamma\in [\pmb \beta]}
\sum_{p=1}^d
     \langle {\pmb \alpha}, {\bf e}_p\rangle \langle 
      \F_{\pmb\gamma-{\pmb \alpha}+{\bf e}_p}(t), {\bf e}_p\rangle
      \Bigg]_{\pmb\alpha\in \Z_{+,k}^4/{\mathcal C}_4, \pmb\beta\in \Z_{+,l}^4/{\mathcal C}_4}$$ for  $l\ge k-1\ge 0$.
   By Burnside's lemma for the cyclic group ${\mathcal C}_4$ \cite{Lint2001},
   the equivariant finite-section Carleman system \eqref{Lorenztrival.eq7}
for the Lorenz--96 model has dimension
$$\frac{1}{4}\Big(
\binom{N+4}{4}-1
\;+\;
\sum_{k=1}^{N} \bigl(\chi_{2\mid k}\,(k/2+1) + 2\,\chi_{4\mid k}\bigr)
\Big)
\;\approx\;
\frac{N^{4}}{96},$$ 
which is roughly {\bf one quarter} of the size of the classical finite-section Carleman
system  \eqref{Lorenztrival.eq5}; see the third row of
Table~\ref{finitesectiondimension.table}.
Here $\chi_{q\mid k}$ denotes the indicator function that takes the value
$1$ when $k$ is a multiple of $q$ and $0$ otherwise.

\begin{figure}[t] 
    \centering

                \includegraphics[width=4.8cm,height=3.8cm]{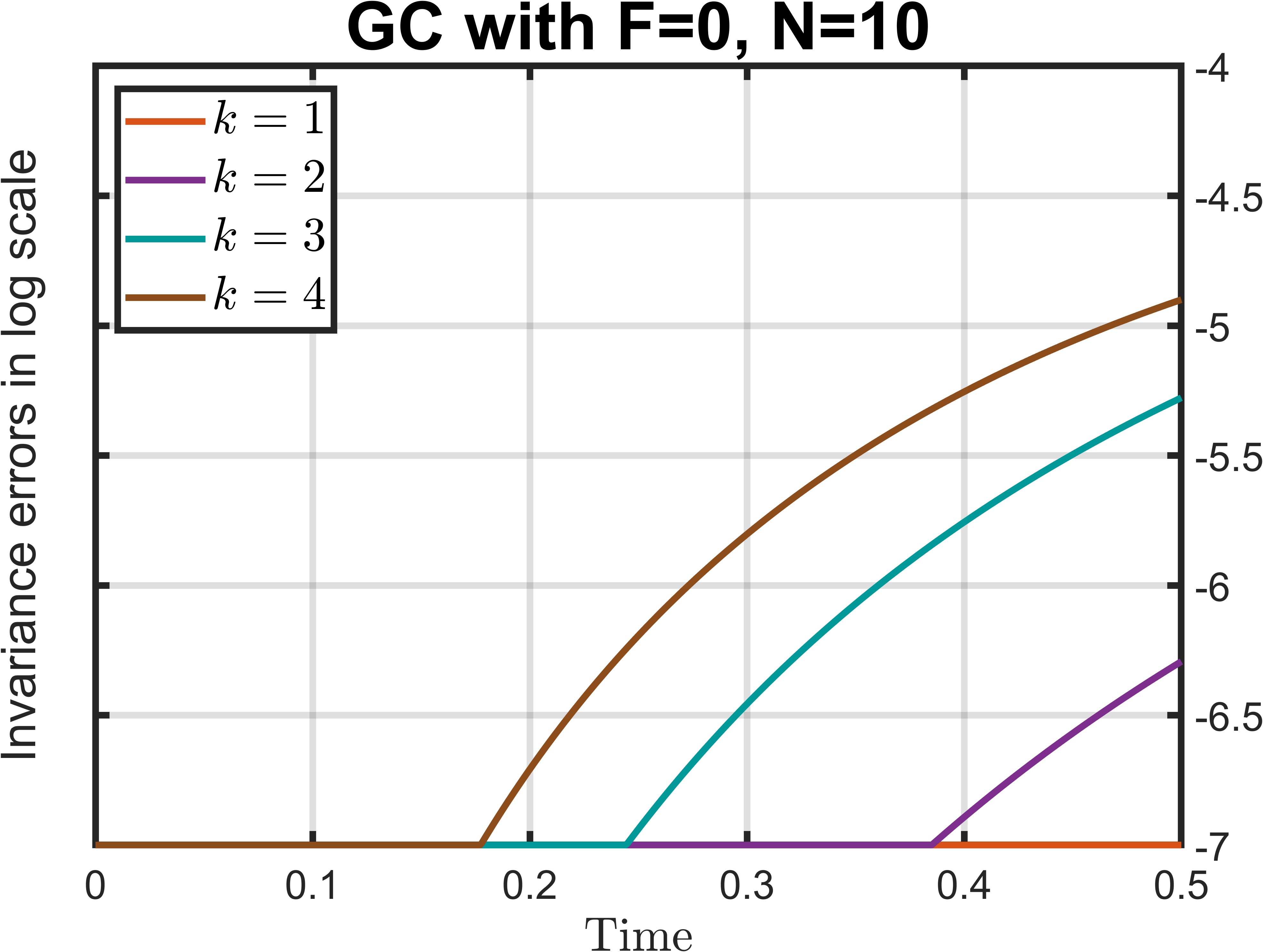}
                   \includegraphics[width=4.8cm,height=3.8cm]{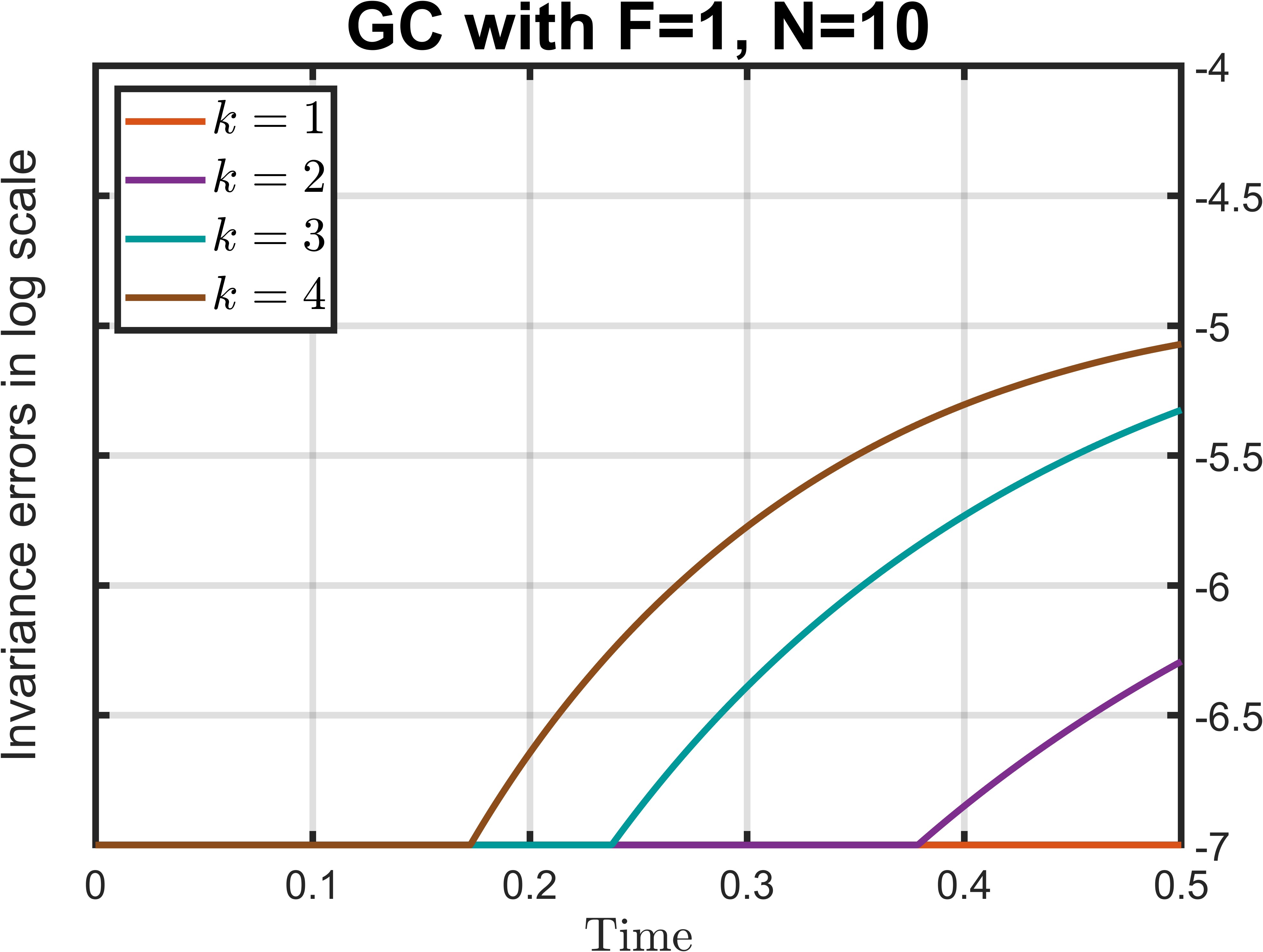}
                          \includegraphics[width=4.8cm,height=3.8cm]{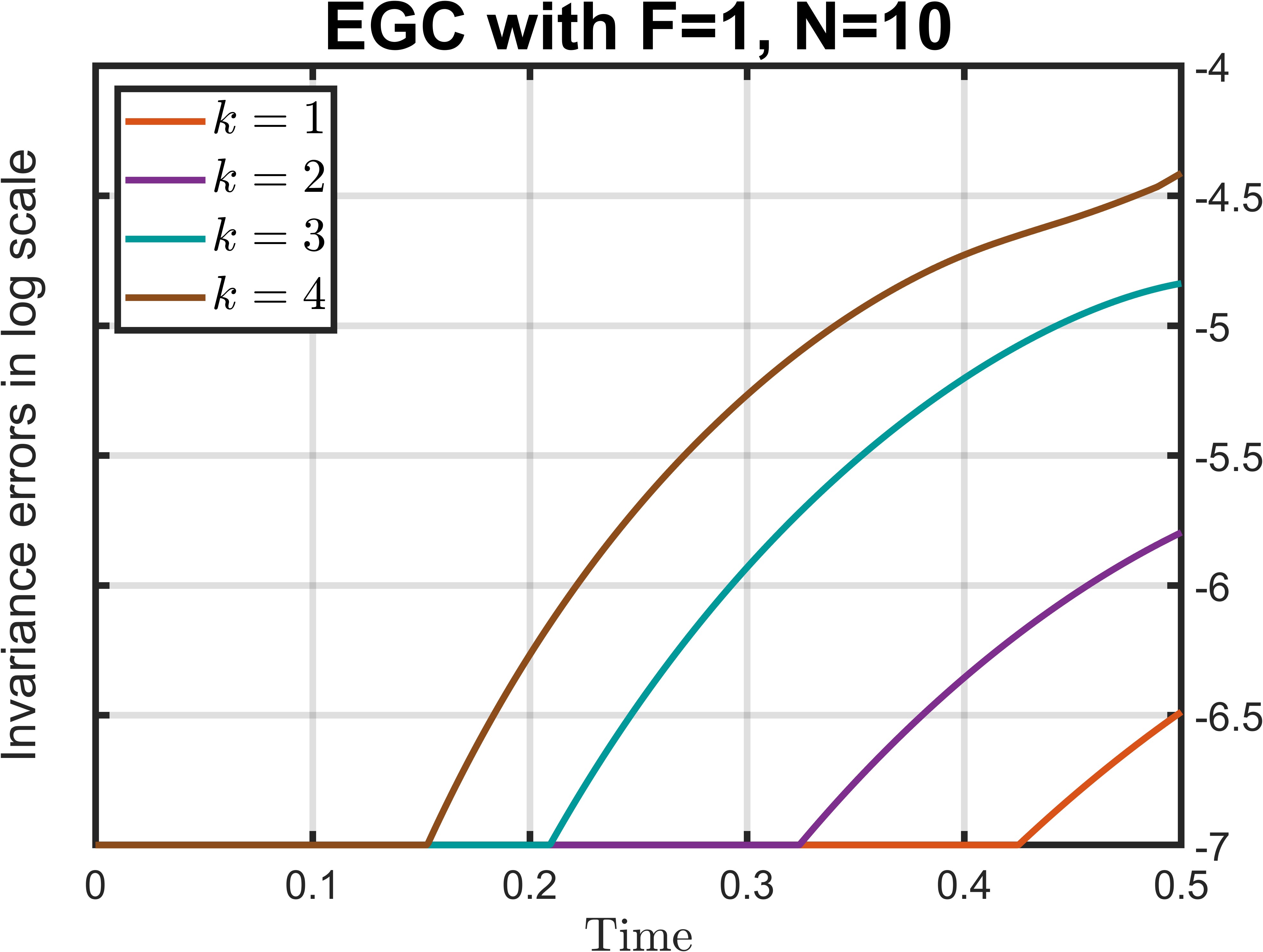} 
                          \\
    
        \includegraphics[width=4.8cm,height=3.8cm]
        {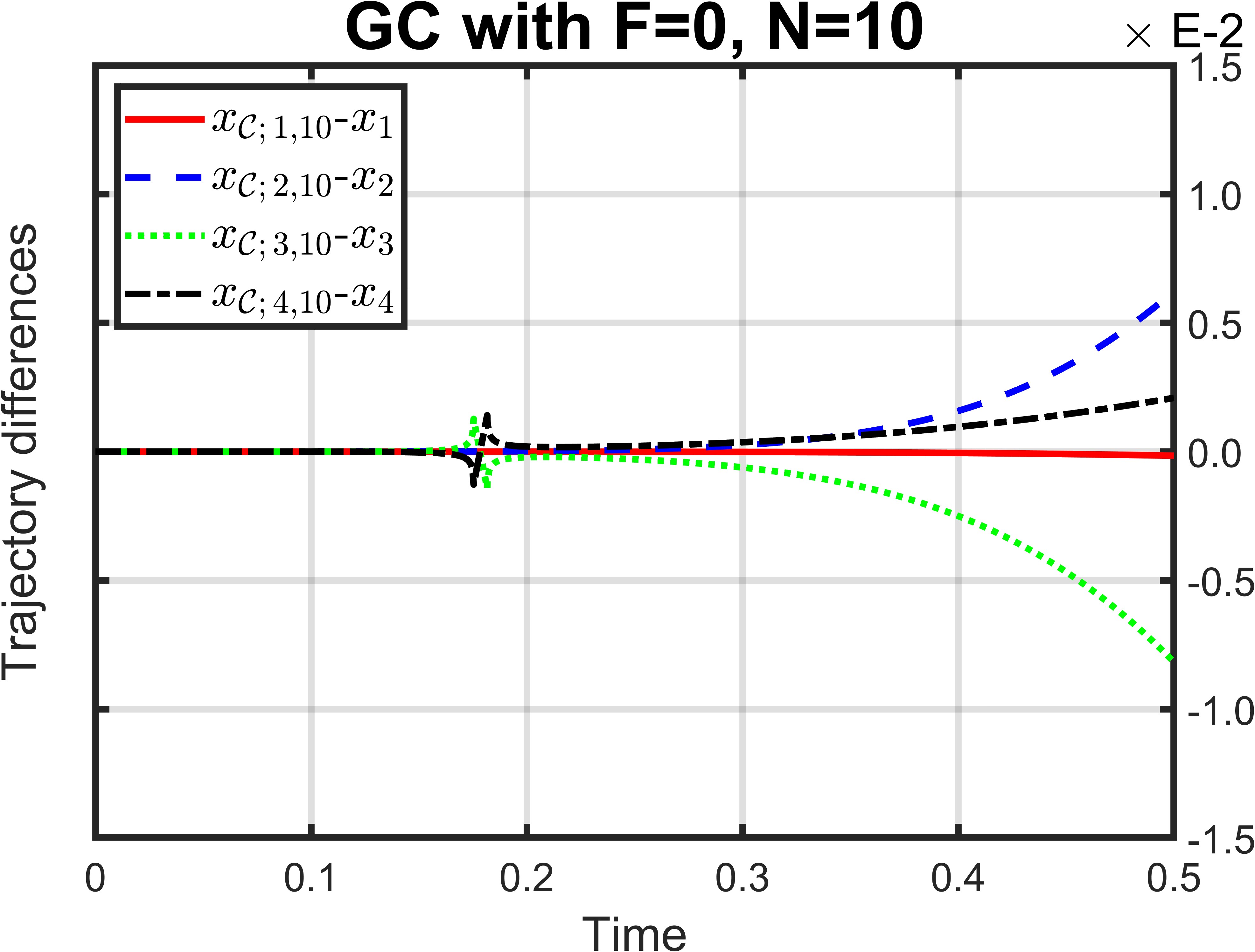}
        \includegraphics[width=4.8cm,height=3.8cm]
        {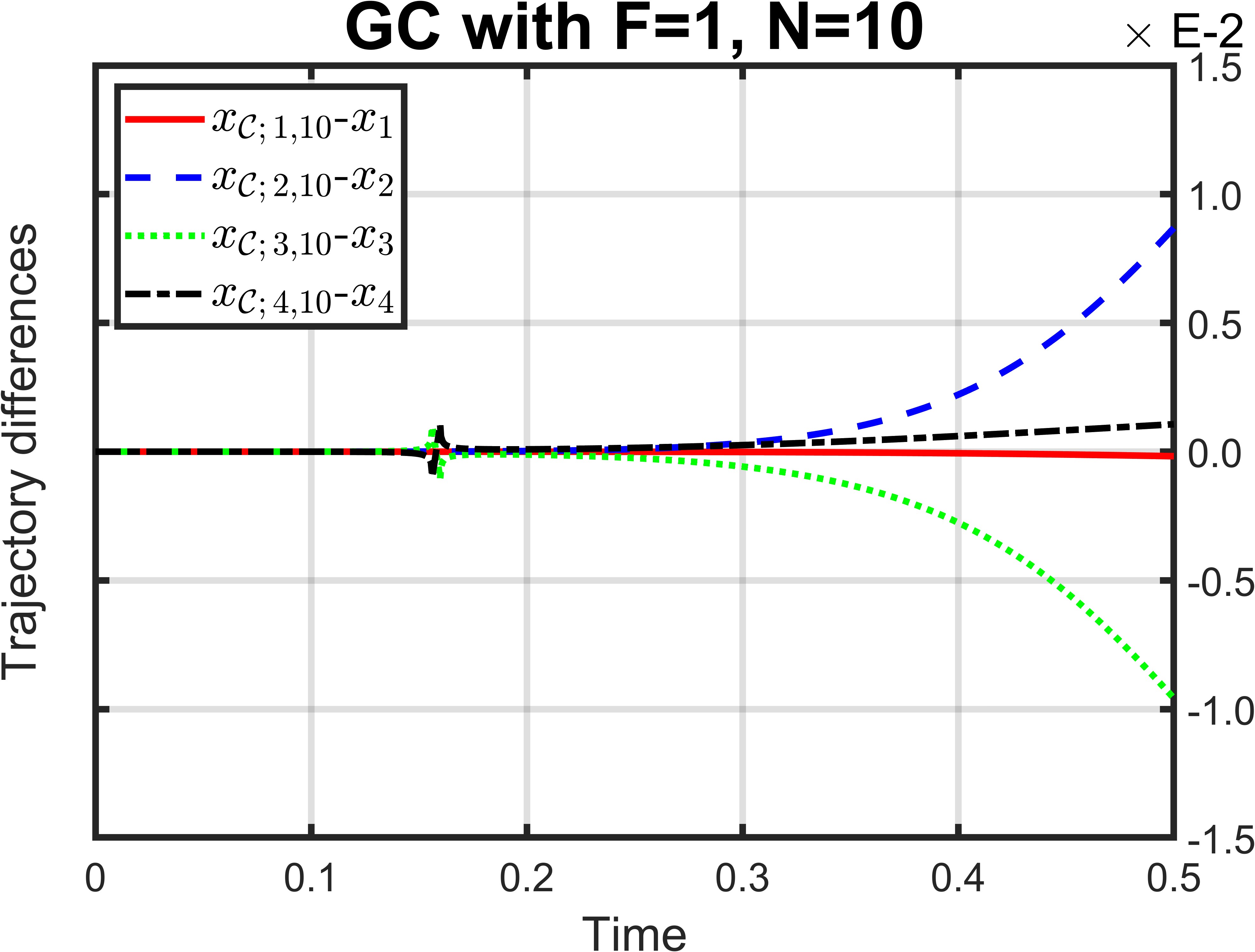}
                \includegraphics[width=4.8cm,height=3.8cm]
        {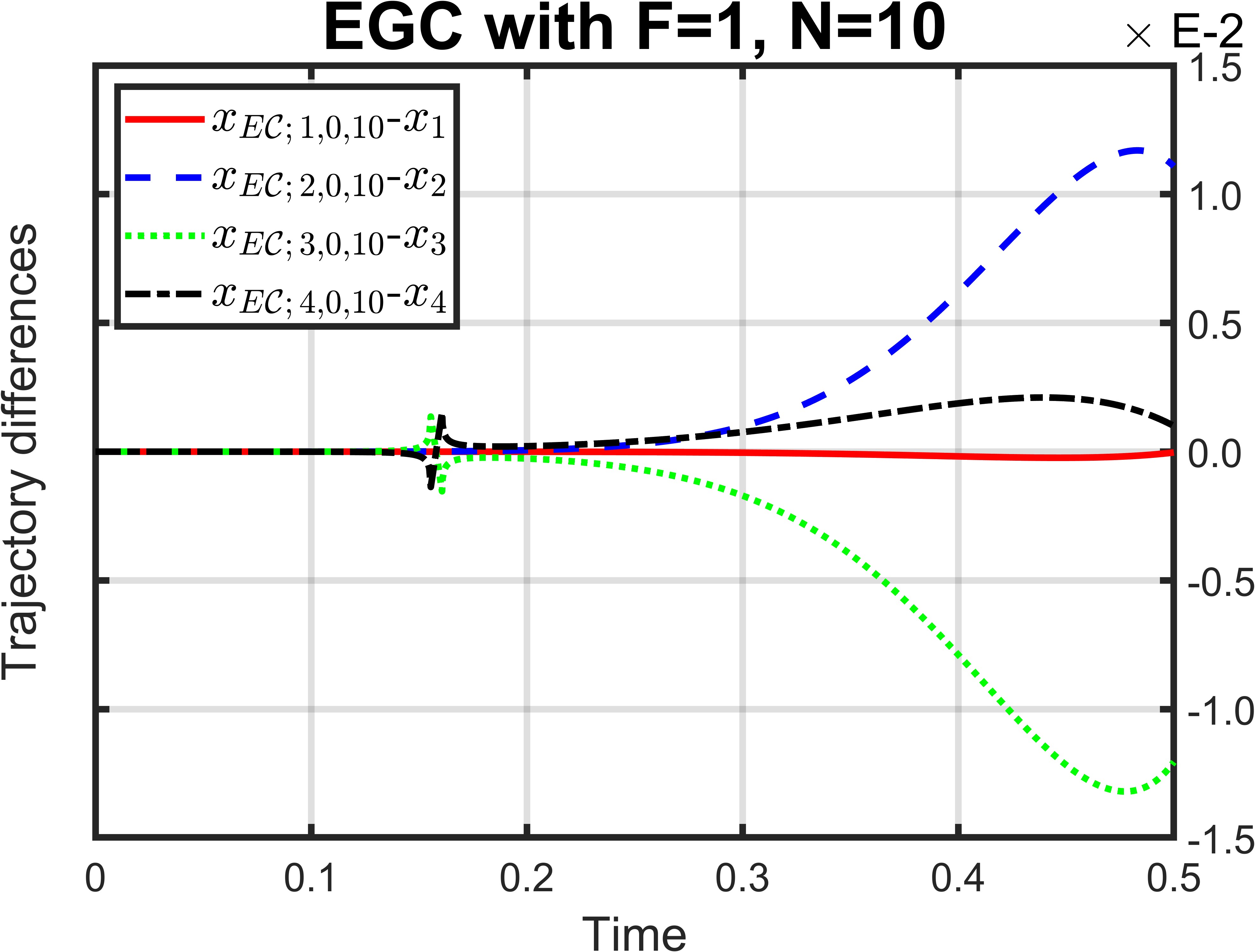}
        \\

    \caption{
The top-left and top-middle panels show the approximation error $\log \max \big\{10^{-7},\, E_k(t,\mathbf{x}_0,N,F)\big\}$, $0 \le t \le \frac{1}{2}$, on a logarithmic scale for the group Carleman linearization \eqref{Lorenztrival.eq6}, with the corresponding trajectory errors shown in the bottom-left and bottom-middle panels. The top-right panel shows the approximation error $\log \max \big\{10^{-7},\, \tilde{E}_k(t,\mathbf{x}_0,N,F)\big\}$, $0 \le t \le \frac{1}{2}$, for the extended group Carleman linearization, while the bottom-right panel displays the corresponding trajectory error. Here  we set $N=10$, take $[x_1(0),x_2(0),x_3(0),x_4(0)] =[-0.2,\;0.8,\;0.5,\;0.7]$, and choose $F=0$ for the left column and $F=1$ for the middle and right columns. 
 }
\label{groupcarleman.figure}
\end{figure}

Write  
 ${\bf y}_{C;k}=
\bigl[y_{C; {\pmb \alpha}}\bigr]_{\pmb{\alpha}\in \mathbb{Z}_{+,k}^{4}/{\mathcal C}_{4}}$ and ${\bf y}_{C;k,N}
=
\bigl[y_{C; {\pmb \alpha},N}\bigr]_{\pmb{\alpha}\in \mathbb{Z}_{+,k}^{4}/{\mathcal C}_{4}}$, 
and define
the approximation  error of
the finite-section approach \eqref{Lorenztrival.eq7} to the group Carleman linearization \eqref{Lorenztrival.eq6} by
 \begin{equation}\label{GC_order_error}
     E_{k}(t, {\bf x}_0,N,F)=\sup_{0\le s\le t}\frac{1}{\kappa_{\Z^4_k/\mathcal{C}_4}}\sum_{\pmb \alpha \in \Z^4_{+, k}/\mathcal{C}_4}\big|y_{{C}: {\pmb \alpha}, N}(s)-y_{{C}; {\pmb \alpha}}(s)\big|.
 \end{equation}
 Our numerical simulations indicate that, for every $k\ge 1$ and every 
$\pmb{\alpha}\in \mathbb{Z}_{+,k}^{4}/{\mathcal C}_{4}$, 
the quantity $y_{C; \pmb{\alpha},N}$ converges to the 
${\mathcal C}_{4}$-invariant homogeneous polynomial ${\bf y}_{\pmb{\alpha}}$ 
exponentially over a finite time interval.
 Shown on the top-left and top-middle panels of Figure~\ref{groupcarleman.figure} are the above approximation errors 
 $E_{k}(t, {\bf x}_0,N,F), 0\le t\le 1/2$, in logarithmic scale for $1\le k\le 4$, where  $\mathbf{x}_0=[-0.2, 0.8, 0.5, 0.7]$, $N=10$, and the corresponding maximal approximation error 
$\max_{0\le t\le 1/2}\log \max\!\left\{10^{-7},\,E_{k}\!\left(t, {\bf x}_0, N,F\right)\right\}, 1\le k\le 4$ in the logarithmic scale is $[-7.0316,-6.2932,-5.2776,-4.8999]$ for $F=0$ (top-left) and $[-7.0165,-6.2931$, $-5.3246,-5.0710]$ for $F=1$ (top-middle).
This  indicates that the proposed Carleman linearization is highly efficient for evaluating invariants associated with the Lorenz--96 system. From those two panels, we also observe that the maximal approximation error grows from $k=1$ to $k=4$ for both $F=0$ and $F=1$, indicating that the accuracy of the finite-section approximation deteriorates as $k$ increases, cf. Theorem \ref{main.thm} and the approximation error estimate \eqref{convergence.eq3}.

Recall that the finite-section approximation $\mathbf{y}_{{C};k,N}$ of the group Carleman linearization approximately recovers the invariant polynomials $\mathbf{y}_{{C};k}$, rather than directly recovering the state vector as in the classical Carleman linearization. 
This motivates us to develop an algorithm to recover the state trajectories approximately by coupling the initial state with the approximate invariant quantities $\mathbf{y}_{{C};k,N}$, $k \geq 1$; see Appendix~\ref{appendix.A}.
We denote the recovered trajectories by
$x_{C;p,N}(t), 1 \leq p \leq 4$ by the procedure in the Appendix. Displayed on the bottom-left and bottom-middle panels of Figure \ref{groupcarleman.figure}
are the absolute errors $x_{C;p,N}(t)-x_p(t),  0 \leq t \leq 1/2$ for $1 \leq p \leq 4$, obtained using the same initial condition, truncation order, and forcing term as in the top row. 
Here the maximal absolute errors $\max_{1\le p\le 4}\sup_{0\le t\le 1/2}|x_{C;p,N}(t)-x_p(t)|$  are 
$0.8200\times 10^{-3}$
for $F=0$ (bottom-left) and
$0.9600\times 10^{-3}$ 
for $F=1$ (bottom-middle).
We observe pronounced ripples near the time at which the original state trajectories $x_3$ and $x_4$ intersect; see Figure \ref{lorenz96.figure}. Moreover, the approximation error between the recovered trajectories obtained using the proposed algorithm described in Appendix~\ref{appendix.A} and the true state trajectories is significantly larger than the error associated with the classical Carleman linearization where the state variables are approximated directly, cf. Figure \ref{classicalcarleman.figure}. A possible explanation is that the recovery procedure requires computing the roots of an approximate polynomial corresponding to the true polynomial $P(w, t)=(w-x_1(t))(w-x_2(t))(w-x_3(t)) (w-x_4(t))$.  It is well known that root-finding is highly sensitive to perturbations in the coefficients especially when a polynomial possesses repeated or nearly repeated roots.
In the setting of Figure~\ref{groupcarleman.figure}, perturbations in the coefficients of the polynomial \(p(w,t)\) are of magnitude approximately
\(10^{-5}\), however, these perturbations are amplified through the trajectory reconstruction process proposed in Appendix \ref{appendix.A}, resulting in reconstruction errors of magnitude approximately \(10^{-3}\).
Consequently, compared with the approximation performance of the finite-section approaches to the classical Carleman linearization and the group classical linearization, shown in the left and middle-left plots of Figure~\ref{classicalcarleman.figure}, the proposed group Carleman linearization exhibits lower accuracy in approximating the original state of the Lorenz--96 system. Nevertheless, we emphasize that the computational complexity required to evaluate the group Carleman linearization is significantly lower than that of the classical Carleman linearization; see Table~\ref{finitesectiondimension.table}.

\begin{figure}[t] 
    \centering
    \setlength{\tabcolsep}{2pt} 
    \renewcommand{\arraystretch}{1.1} 

    \begin{tabular}{cccc}
   \includegraphics[width=3.8cm,height=3.2cm]{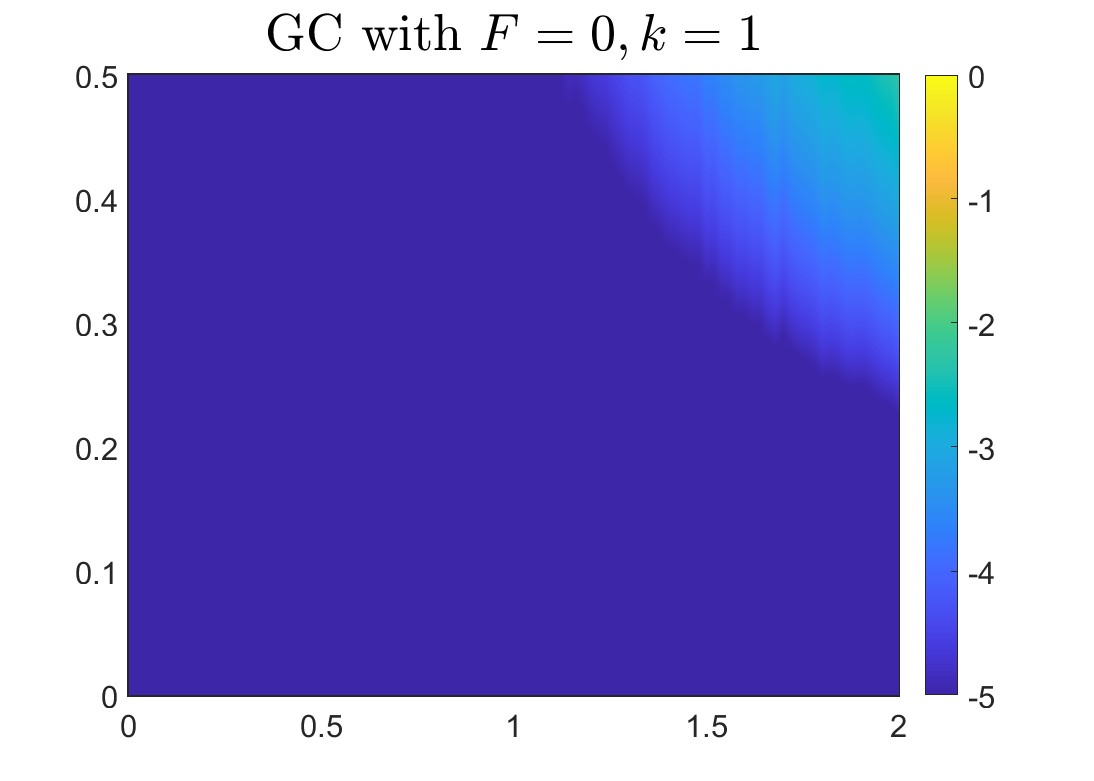}  &
          \includegraphics[width=3.8cm,height=3.2cm]{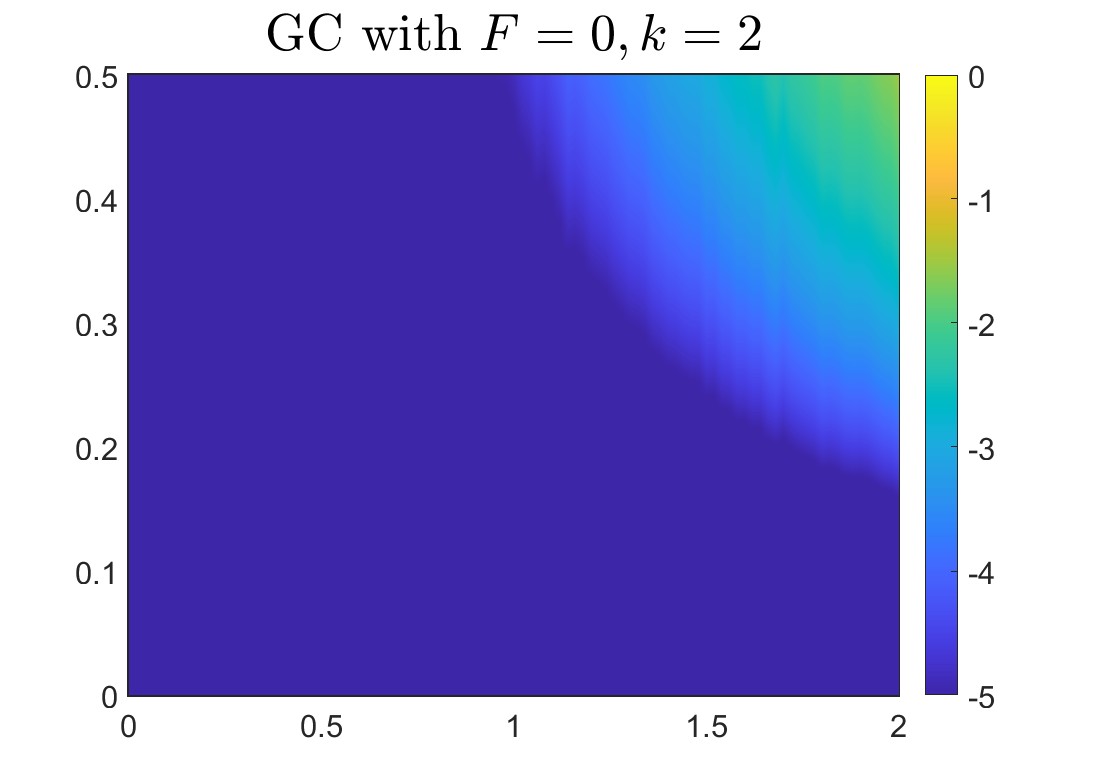} &
           \includegraphics[width=3.8cm,height=3.2cm]{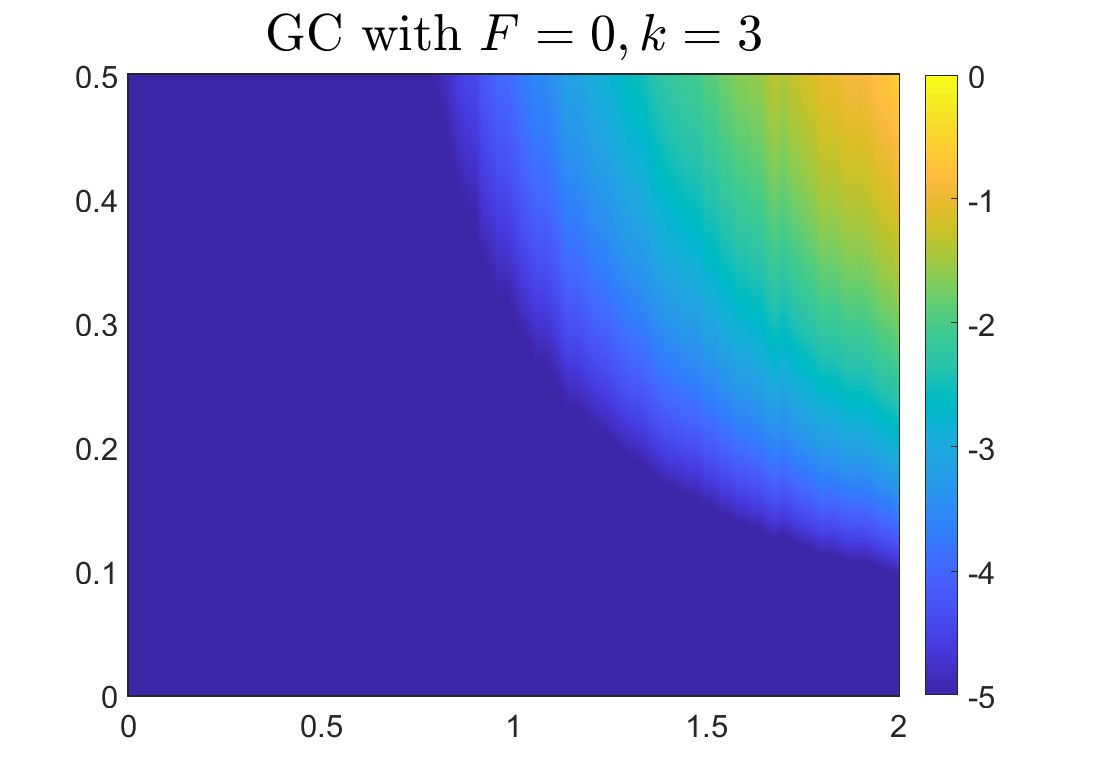} & 
            \includegraphics[width=3.8cm,height=3.2cm]{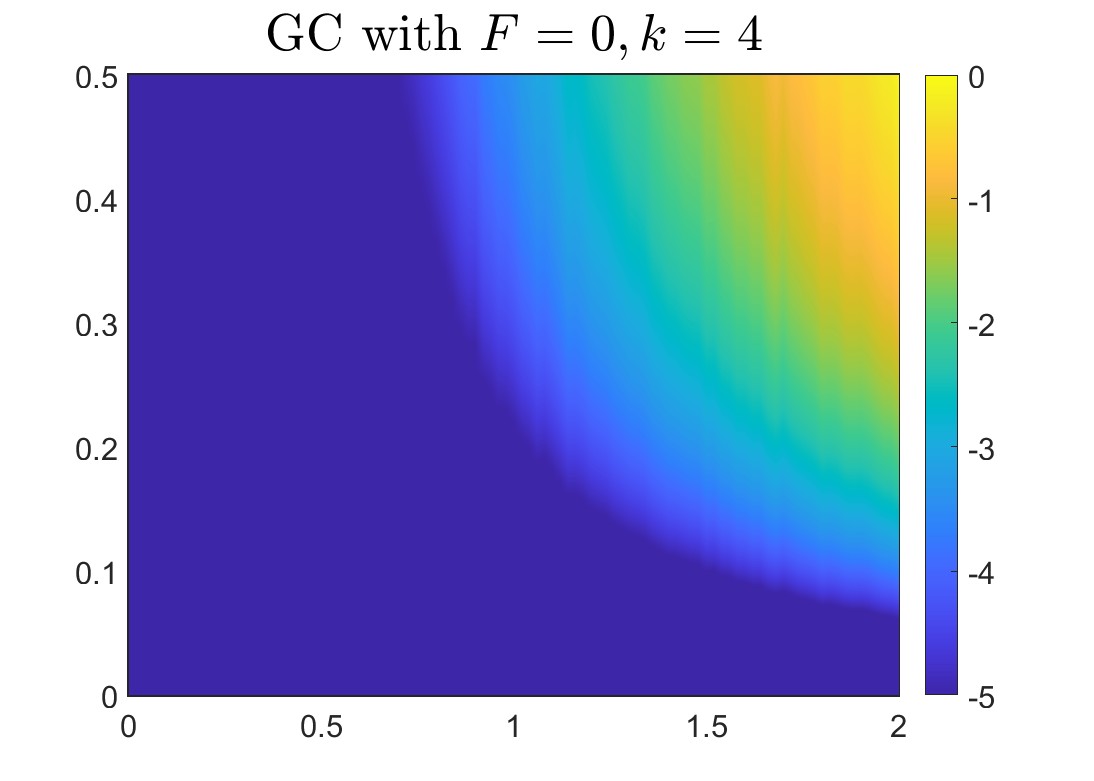}
    \\
        \includegraphics[width=3.8cm,height=3.2cm]{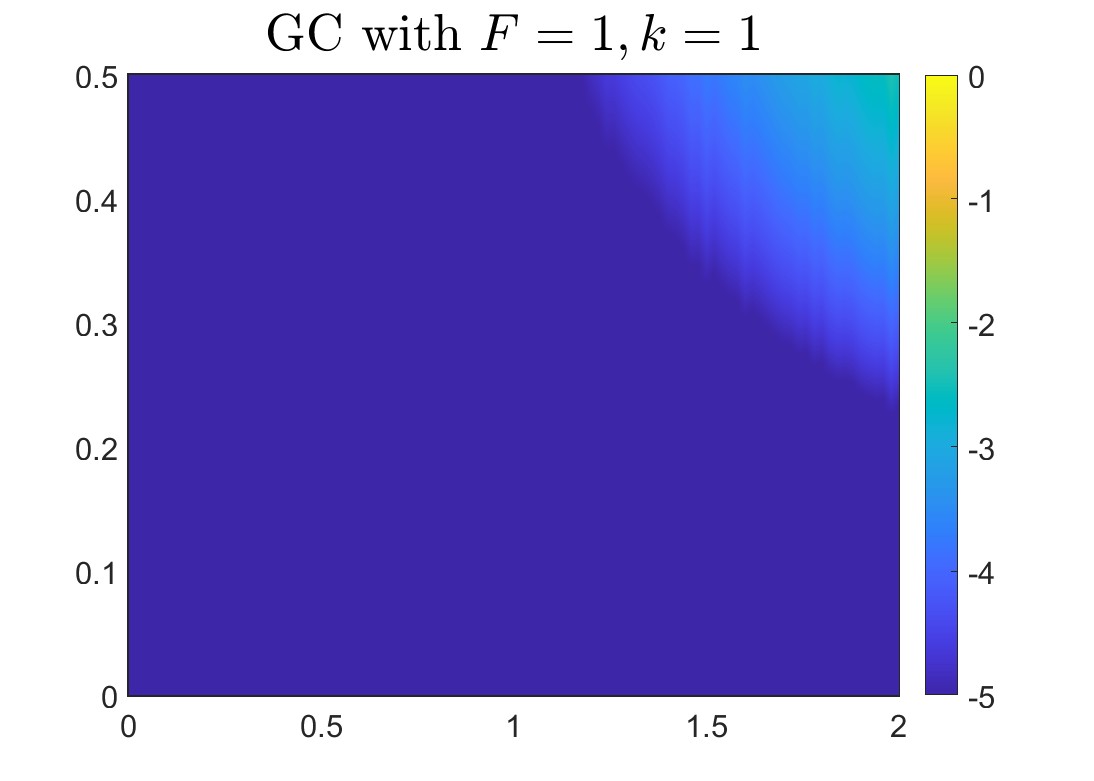}  &
          \includegraphics[width=3.8cm,height=3.2cm]{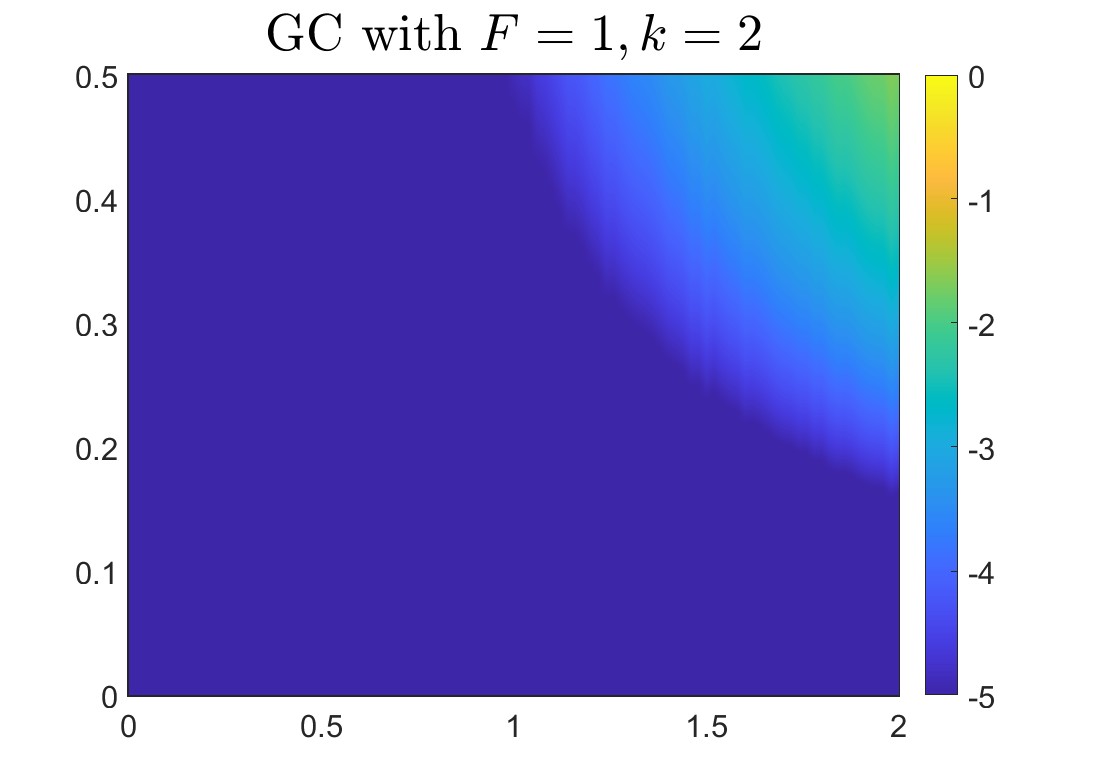} &
           \includegraphics[width=3.8cm,height=3.2cm]{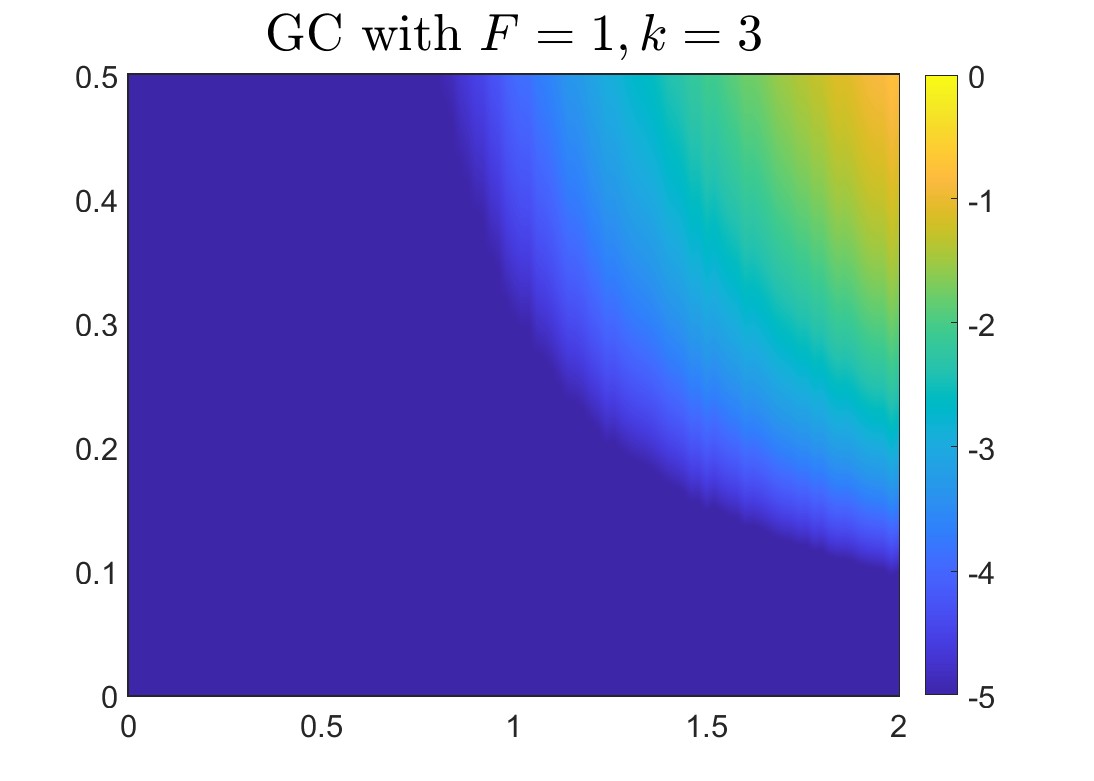} & 
            \includegraphics[width=3.8cm,height=3.2cm]{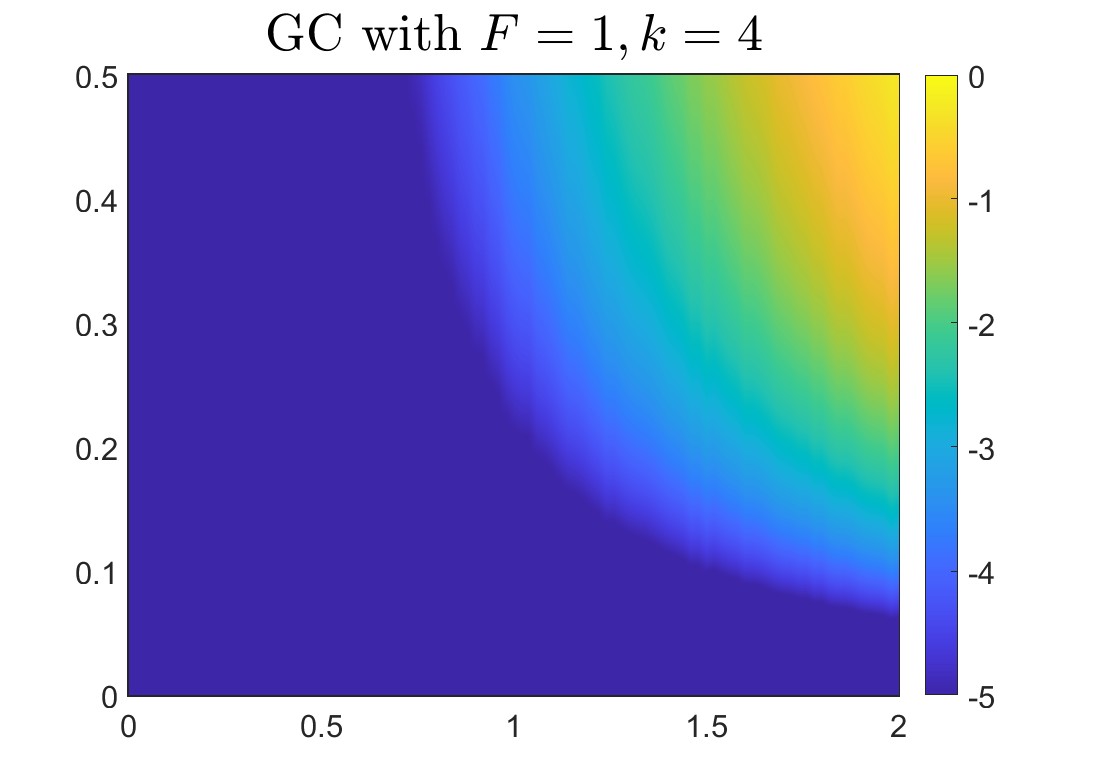}
    \\
            \includegraphics[width=3.8cm,height=3.2cm]{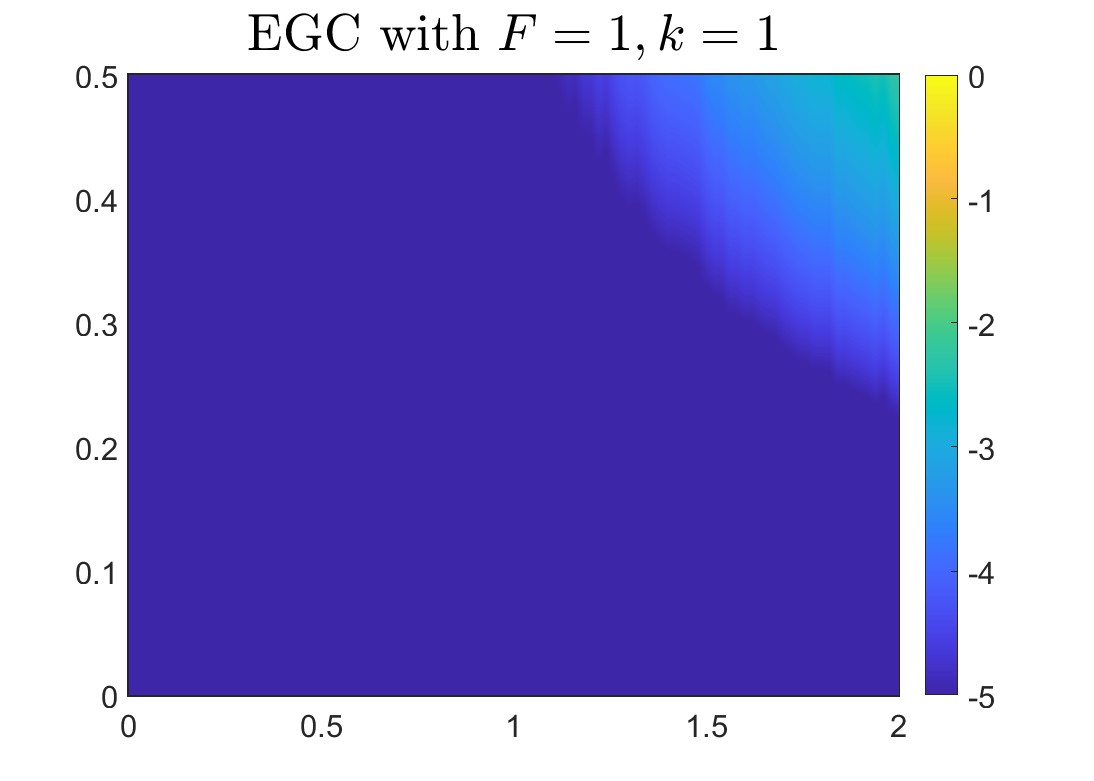}  &
          \includegraphics[width=3.8cm,height=3.2cm]{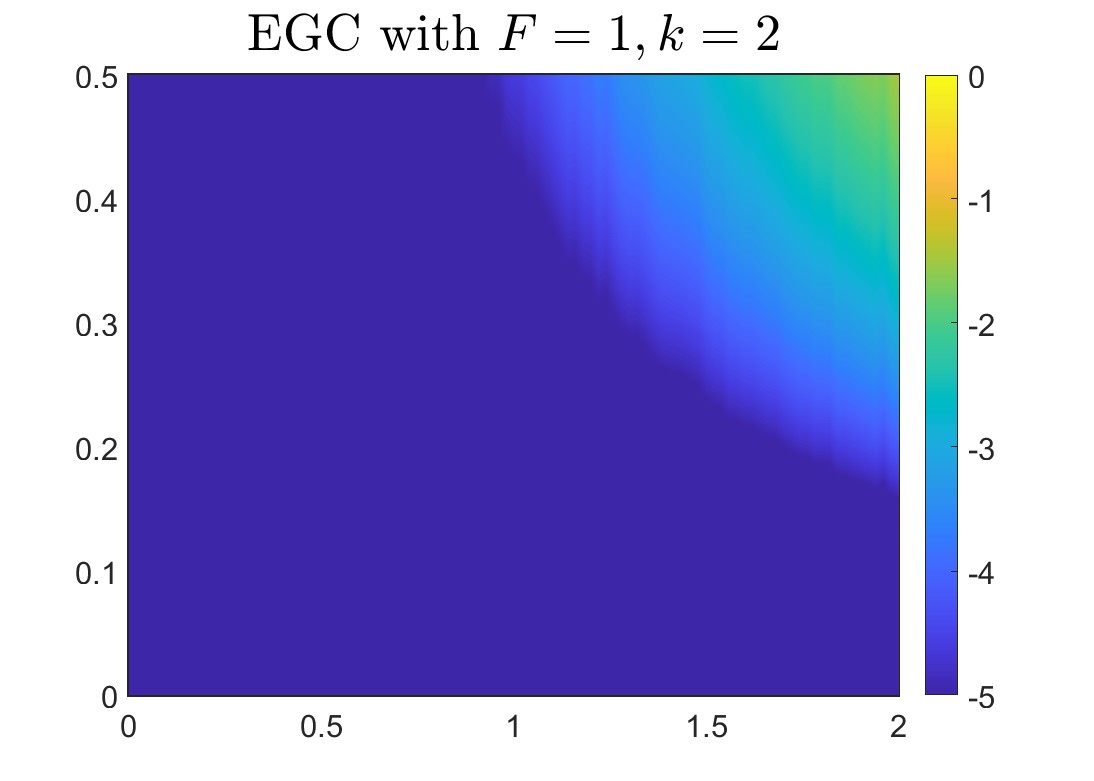} &
           \includegraphics[width=3.8cm,height=3.2cm]{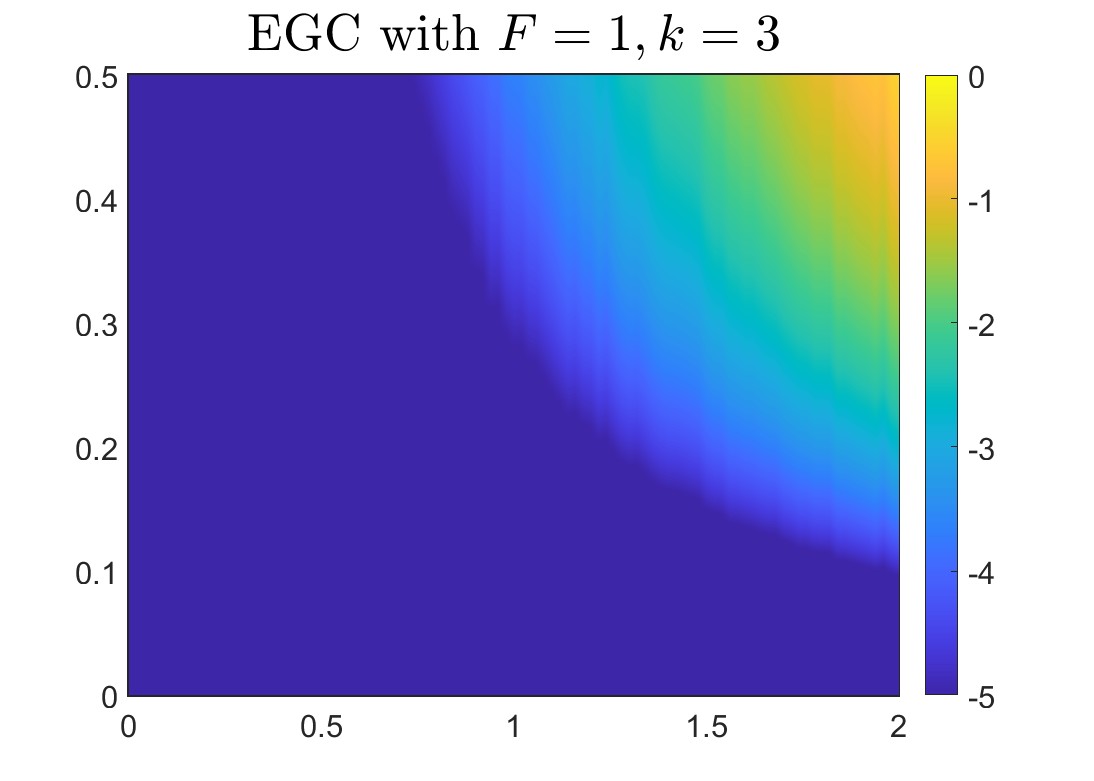} & 
            \includegraphics[width=3.8cm,height=3.2cm]{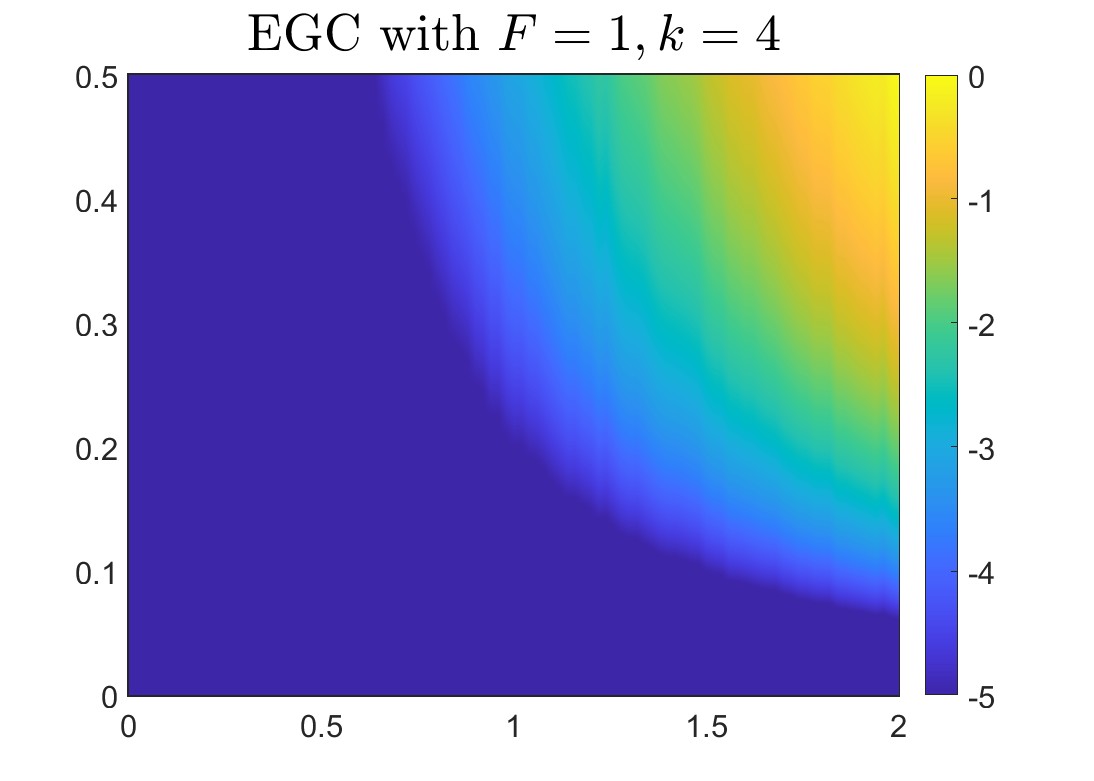}
       
    \end{tabular}

    \caption{
 The top and middle rows show heat maps of the average approximation errors $\log\!\big(\min\!\{1,\max\{10^{-5},E_{k,\|{\bf x}_0\|_\infty}(t,N,F)\}\}\big)$ for the finite-section approximation of the group Carleman (GC) linearization \eqref{Lorenztrival.eq6}, computed from 2000 random trials for each fixed upper bound $\|{\bf x}_0\|_\infty$. The bottom row shows the corresponding heat maps of $\log\!\big(\min\!\{1,\max\{10^{-5},\tilde{E}_{k,\|{\bf x}_0\|_\infty}(t,N,F)\}\}\big)$ for the extended group Carleman (EGC) linearization \eqref{Lorenztrival.eq15}. Here, $N=10$, $F=0$ for the top row, $F=1$ for the middle and bottom rows, and $k=1,2,3,4$ from left to right. The horizontal axis denotes the upper bound $\|{\bf x}_0\|_\infty\in[0,2] $ on the initial condition. The EGC heat map for $F=0$ is omitted since it coincides with that of the GC. 
}
    \label{group_carleman_error_orders}
\end{figure}

We also test the performance of group Carleman linearization for different initials. Shown in  Figure ~\ref{group_carleman_error_orders}
is the  approximation  error 
    $$ E_{k, u}(t, N,F)=\sup_{\|{\bf x}_0\|_{\infty}=u}
      E_{k}(t, {\bf x}_0 ,N,F)$$
 in logarithmic scale, where
the color scale indicates the logarithmic approximation error, ranging from blue (smaller errors) to yellow (larger errors).
We observe that the approximation accuracy generally deteriorates as the derivative order $k$ increases and the initial moves away from the origin. For $k=1$, the finite-section approximation performs reasonably well over the entire time interval $0 \le t \le 1/2$ when the initial condition satisfies $\|\mathbf{x}_0\|_\infty \le 1$. On the other hand, the approximation error grows significantly as both the initial-condition bound and time increase.  
In particular, for \(k = 4\), the approximation degrades significantly as \(\Vert{}\mathbf{x}_0\Vert{}_\infty\) approaches \(2\) and \(t\) nears \(1/2\), rendering the finite-section approximation less effective in this regime. As suggested by  the estimate \eqref{main.thm.eq5} in Theorem \ref{main.thm}, this occurs because \(k = 4\) is not substantially smaller than the truncation order \(N = 10\).

For  the  Lorenz-96 system \eqref{Lorenztrival.eq3} for the extended state $\tilde {\bf x}=[x_1, x_2, x_3, x_4, x_5]^\top$,
with the equivalence under cyclic permutations for the original state variable ${\bf x}=[x_1, x_2, x_3, x_4]^\top$ into consideration, 
following \eqref{yalpham.eq12}  and \eqref{finitesection.def}, 
its Carleman linearization 
and the corresponding finite-section approximation of order $N$ are given by 
\begin{eqnarray}  \label {Lorenztrival.eq14}
\dot {\bf z}_{k} & = & 
\left [\begin{array}{c}
\dot {\bf y}_{ 0, k}  \\
\dot {\bf y}_{1, k-1}\\
  \vdots\\
 \dot {\bf y}_{k, 0}
\end{array}\right]=
\left [\begin{array}{ccccc}
{\bf 0} &  \\
 {\bf A}_{C; 1, 0} & {\bf A}_{C; 1, 1}\\
 & \ddots & \ddots\\
 & &  {\bf A}_{C; k, k-1} & {\bf A}_{C; k, k}
\end{array}\right]
\left [\begin{array}{c}
 {\bf y}_{0, k}  \\
 {\bf y}_{1, k-1}\\
  \vdots\\
 {\bf y}_{k, 0}
\end{array}\right]\nonumber\\
& & +  \left [\begin{array}{cccccc}
 {\bf 0} & {\bf 0} &  \\
 & & {\bf A}_{C; 1, 2}\\
& & &  & \ddots\\
&   & &  & &   {\bf A}_{C; k, k+1}
\end{array}\right]
\left [\begin{array}{c}
{\bf y}_{ 0, k+1}\\
{\bf y}_{1, k}\\
 {\bf y}_{ 2, k-1}\\
  \vdots\\
 {\bf y}_{ k+1, 0}
\end{array}\right]\nonumber\\
& =: &  {\bf C}_{C; k,k} {\bf z}_{k}+ 
{\bf C}_{C; k,k+1} {\bf z}_{k+1}
\ \ {\rm with\  the\  initial} \   {\bf z}_{ k}(0)={\bf z}_{k}^0,
\end{eqnarray}
for $k\ge 1$,
and 
\begin{eqnarray}  \label {Lorenztrival.eq15}
\left\{\begin{array}{l}
\dot {\bf z}_{k, N} =
 {\bf C}_{C; k,k} {\bf z}_{ k, N}+ 
{\bf C}_{C; k,k+1} {\bf z}_{ k+1, N}, \ 1\le k\le N-1,\\
\dot {\bf z}_{ N, N}  =  
 {\bf C}_{C; N,N} {\bf z}_{N, N}
 \end{array}\right. 
 \end{eqnarray}
with  the initials  
 ${\bf z}_{k, N}(0)={\bf z}_{k}^0, 1\le k\le N$,
 where
\begin{equation*}
{\bf z}_{k}=\begin{bmatrix}
{\bf y}_{0, k}\\ {\bf y}_{ 1, k-1}\\ \vdots\\ {\bf y}_{ k-1, 1}\\ {\bf y}_{ k, 0}\end{bmatrix}=
\begin{bmatrix}
x_{d+1}^k \\   x_{d+1}^{k-1} {\bf y}_{C; 1}\\ \vdots\\  x_{d+1} {\bf y}_{C; k-1}\\ {\bf y}_{C; k}\end{bmatrix}, \ \ {\bf z}_{ k}^0=\begin{bmatrix}
1 \\   {\bf y}_{C; 1}^0\\ \vdots\\   {\bf y}_{C;k-1}^0\\ {\bf y}_{C; k}^0\end{bmatrix} \ \ {\rm and}\ 
\  {\bf z}_{k, N} = 
\left [\begin{array}{c}
 {\bf y}_{ 0, k, N}  \\
 {\bf y}_{1, k-1, N}\\
  \vdots\\
{\bf y}_{ k, 0, N}
\end{array}\right].
\end{equation*}
   By Burnside's lemma for the cyclic group ${\mathcal C}_4$ \cite{Lint2001},
   the  finite-section Carleman system \eqref{Lorenztrival.eq15}
for the Lorenz--96 model has dimension
$$\frac{1}{4}
\sum_{m=1}^N
\Big(
\binom{m+4}{4}
\;+\;
\sum_{k=1}^{m} \bigl(\chi_{2\mid k}\,(k/2+1) + 2\,\chi_{4\mid k}\bigr)
\Big)
\;\approx\;
\frac{N^{5}}{480},$$ 
which is roughly {\bf one quarter} of the size of the extended classical finite-section Carleman
system  \eqref{Lorenztrival.eq5} without the cyclic equivalence into consideration; see the  forth row of
Table~\ref{finitesectiondimension.table}.
The above  dimension is {\bf much  larger} than that of the  finite-section 
Carleman system \eqref{Lorenztrival.eq7}, however due to the upper-triangular block structure of the state matrix in  \eqref{Lorenztrival.eq15} and the lower-traingular structure for the diagonal block in \eqref{Lorenztrival.eq14}, the system can be decomposed into a family of 
dynamical subsystems of dimension approximately $k^4/96,  1\le k\le N$, and  each of these can be further decomposed into a family of dynamical 
systems of dimension $k^3/24,  1\le l\le k$,
which is {\bf significantly smaller} than the dimension of the 
finite-section Carleman system \eqref{Lorenztrival.eq7}.
Write $
{\bf y}_{k,0, N}
=
\bigl[y_{{\pmb \alpha},N}\bigr]_{\pmb{\alpha}\in \mathbb{Z}_{+,k}^{4}/{\mathcal C}_{4}}$.
 Then it follows from  \eqref{convergence.eq3}  that for every $k\ge 1$, 
 the sequence $y_{\pmb \alpha, N}, {\pmb \alpha}\in {\mathbb Z}_{+, k}^4, N\ge k$, converges to ${\bf y}_{\pmb \alpha}$ exponentially  in a  time range.
 
 Shown on the top right of 
 Figure~\ref{groupcarleman.figure} is   the approximation error, on a logarithmic scale,
 associated with the finite-section approximation of order $N\ge 1$ to the Carleman linearization of the dynamical system \eqref{Lorenz96.def}, defined by \begin{equation}\label{tildeEk.def0} \tilde E_{k}(t,\x_0,N,F) =\log_{10}\max\Big\{10^{-5}, \sup_{0\le s\le t} \frac{1}{\kappa_{\Z^4_k/\mathcal{C}_4}} \sum_{\pmb{\alpha}\in\Z^4_k/\mathcal{C}_4} \bigl|y_{\pmb{\alpha},0}(s)-z_{\pmb{\alpha},0,N}(s)\bigr| \Big\}, \end{equation} where $\mathbf{x}_0=[-0.2,\,0.8,\,0.5,\,0.7]$, $N=10$, $F=1$, and  $1\le k\le 4$. Here, $z_{\pmb{\alpha},0,N}$, with $\pmb{\alpha}\in\Z^4_k/\mathcal{C}_4$, denotes a component of the $k$th block $z_{k,N}$ of the finite-section approximation, and $\kappa_{\Z^4_k/\mathcal{C}_4}$ denotes the cardinality of the quotient set $\Z^4_k/\mathcal{C}_4$.  The maximal approximation error  $\tilde E_{k}(t,\x_0,N,F)$ over the time range $0\le t\le 1/2$ is  $[-6.4872,-5.7962,-4.8373,-4.4124]$.
 Shown on the bottom right of 
 Figure~\ref{groupcarleman.figure} is the  difference between the recovered trajectories $x_{EC;p,N}(t)$ via the procedure in the appendix and the true trajectories $x_p(t), 0\le t\le 1/2$. The maximal  absolute error $\max_{1\le p\le 4}\sup_{0\le t\le  1/2}|x_{EC;p,N}(t)-x_p(t)|$ is $1.3200\times 10^{-2}$.

Figure~\ref{group_carleman_error_orders} shows the approximation error 
$$\tilde E_{k,u}(t,N,F) =\max_{\|\mathbf{x}_0\|=u}\tilde E_k(t,\mathbf{x}_0,N,F)$$
for the extended group Carleman linearization, where the initial conditions $\mathbf{x}_0$ are chosen from the domain $[-2,2]^4$.
Here only the case $F=1$ is shown because the average approximation errors of the extended group Carleman (EGC) and standard group Carleman (GC) methods are identical when $F=0$. 
It appears that, for $F \neq 0$, the approximation errors associated with the invariants are of essentially the same magnitude as those obtained using the non-extended Carleman linearization presented in the middle row of the figure, with only slight differences being observed.
 Consequently, the finite-section approximation $\mathbf{y}_{\mathcal{C};k,N}$ of the group Carleman linearization recovers the invariant polynomials $\mathbf{y}_{\mathcal{C};k}$ with a level of accuracy comparable to that achieved by the non-extended formulation. A notable advantage of the extended Carleman framework, however, is that it admits a rigorous mathematical {\bf guarantee} of exponential convergence.

\section{Proof of Theorem  \ref{main.thm}}
\label{proof.section}

We adapt the approach of \cite{Amini2022} to establish Theorem~\ref{main.thm}.
To prove Theorem \ref{main.thm},
we  need  a bound estimate 
for the state vector ${\bf x}$
of the dynamical system \eqref{group.original.eq},
which is  a slight improvement over the conclusion established in \cite[Lemma 5.2]{Amini2022}, where $D_0=0$ and $D_1$ and $D_2$ are replaced by their maximum $\max(D_1, D_2)$.

\begin{lemma} \label{maintheoremanalytic.lem2}
Consider  the ${\mathcal G}$-equivariant dynamical system \eqref{group.original.eq} associated with the  state vector  ${\bf x}$ and  the governing function ${\F}$ satisfying
Assumption \ref{group.assumption}. 
Take  a constant $M_0$ satisfying
 \begin{equation} \label{maintheoremanalytic.lem2.eq1}
 \|{\bf x}_0\|_\infty<M_0\le R/e.\end{equation}
    Then 
   \begin{equation} \label{maintheoremanalytic.lem2.eq2}
   \|{\x}(t)\|_\infty\le M_0\ \   {\rm for \  all} \ 0\le t\le 
   \frac{D_1 (e-1)+D_2}{ R(e-1)}
 \ln \frac{M_0+ \frac{D_0 R(e-1)}{D_1 (e-1)+D_2} }{\|{\bf x}_0\|_\infty+\frac{D_0 R(e-1)}{D_1 (e-1)+D_2} },
   \end{equation}
   where $D_0, D_1, D_2$ and $R$ are the constants in Assumption \ref{group.assumption}. 
   \end{lemma}

\begin{proof} 
We follow the arguments used in the proof in \cite[Lemma B.1]{chen2025b} and
\cite[Lemma 5.2]{Amini2022}. For the completeness of this paper, we include a sketch of the proof. 
If $\|{\x}(t)\|_{\infty }\leq M_0$ for all $t\geq 0$, the proof is completed.
Otherwise, by the continuity of $ {\bf x}(t)$ there exists some $T>0$ such that $\| {\x}(t)\|_{\infty}\leq M_0$ on $[0, T]$ and
\begin{align}\label{group.maintheoremanalytic.lem2.pfeq1}
   \|{\x}(T)\|_{\infty}= M_0.
\end{align}
By direct computation, 
we obtain
\begin{eqnarray*}
\| {\bf x}(t)\|_\infty & \le &
\| {\bf x}(0)\|_\infty
+\int_{0}^t \|{\F}(s,{\x}(s))\|_1 ds \\
 &\leq &  \| {\bf x}(0)\|_\infty
 +\sum_{l=0}^\infty \sum_{\pmb \gamma \in\Z_{+,l}^d}\sup_{t\ge 0}
 \| {\bf F}_{\pmb \gamma}\|_1
 \int_{0}^t \|{\x}(s)\|_{\infty}^l ds\\
 & \le &  \| {\bf x}(0)\|_\infty +D_0 t
+ \Big(\frac{D_1}{R}+\sum_{l=2}^\infty D_2 R^{-l} M_0^{l-1}\Big)
\int_{0}^t\|{\x}(s)\|_{\infty} ds\\
&\leq &  \| {\bf x}(0)\|_\infty+D_0 t+ \Big(\frac{D_1}{R}+\frac{D_2 }{R(e-1)}\Big)\int_{0}^t\|{\x}(s)\|_{\infty} ds, \ \   0\le t\le T,
\end{eqnarray*}
where the first inequality holds by 
integrating both sides of the dynamical system 
\eqref{group.original.eq}, the second one  is obtained  from \eqref{group.mac.coeffs}, the third one follows from Assumption \ref{group.assumption}
and the selection of the time range $T$, and the last one is true by  \eqref{maintheoremanalytic.lem2.eq1}. 
Therefore, by  the Gronwall's inequality, we have
\begin{align}\label{maintheoremanalytic.lem2.pfeq2}
   \|{\x}(t)\|_\infty \le \Big(\|{\bf x}_0\|_\infty+ \frac{D_0 R(e-1)}{D_1 (e-1)+D_2}\Big)
   \exp\Big(\frac{D_1 (e-1)+D_2}{ R(e-1)} t \Big)-
   \frac{D_0 R(e-1)}{D_1 (e-1)+D_2},
\end{align}
where $0\le t\le T$.
This together with  \eqref{group.maintheoremanalytic.lem2.pfeq1} completes the proof.
\end{proof}

\smallskip

 A key step in the proof of Theorem \ref{main.thm} is to estimate the operator norm of the block matrices 
 $ {\bf C}_{k,l}(t)$ in \eqref{yalpham.eq12}.
 Here for $1\le k\le l$, the operator norm is given by 
$$\|{\bf C}_{k,l}(t)\|_{{\mathcal B}_\infty}=\sup_{{\bf w}\ne 0} 
\frac{\| {\bf C}_{k,l}(t){\bf w}\|_\infty}{\|{\bf w}\|_\infty},$$
which quantifies the maximal amplification of bounded sequences under the action of the matrix $ {\bf C}_{k, l}$.
 Comparing with \cite[Lemma 5.1]{Amini2022} where the Schur norm
 $$\|{\bf A}_{k,l}(t)\|_{{\mathcal S}}= 
 \max_{1\le p\le \infty} \sup_{{\bf w}\ne 0} 
\frac{\|{\bf A}_{k,l}(t){\bf w}\|_p}{\|{\bf w}\|_p},
$$ rather than the operator norm on bounded sequences, is derived for the block matrices  ${\bf A}_{k,l}$ arising in the classical Carleman linearization with $X_k={\mathbb Z}_{+, k}^d$ and ${\mathcal G}$ containing the identity matrix only.
We remark that the upper‑bound estimate for the operator norm in Lemma \ref{group.maintheoremanalytic.lem1} may {\bf not} hold for an arbitrary group ${\mathcal G}$
 if the operator norm $\|{\bf C}_{k,l}(t)\|_{{\mathcal B}_\infty}$ is replaced by the Schur norm  $\|{\bf C}_{k,l}(t)\|_{\mathcal S}$ .

\begin{lemma}\label{group.maintheoremanalytic.lem1}
    Let  $\F$ be the governing function in the dynamical system \eqref{group.original.eq} that has  the Maclaurin expansion  \eqref{group.mac.coeffs} and
    satisfies Assumption \ref{group.assumption}, 
and let ${\bf C}_{k,l}(t), k,l\ge 1$ be defined as in \eqref{yalpham.eq12}. Then
        \begin{equation} \label{maintheoremanalytic.lem1.eq1}
        \sup_{t\geq 0}\|  {\bf C}_{k,k}(t)\|_{ {\mathcal B}_\infty}
      \leq \Big(\frac{D_0}{a}+\frac{D_1}{R}\Big) k \ \ \text{for  all} \   k\ge 1,
    \end{equation}
    and
    \begin{equation} \label{maintheoremanalytic.lem1.eq2}
        \sup_{t\geq 0}\| {\bf C}_{k,l}(t)\|_{ {\mathcal B}_\infty}
      \leq D_2kR^{k-l-1} \ \ \text{for all}  \ 1\le k\leq l-1,
    \end{equation}
    where $D_0, D_1, D_2$ and $R$ are the constants in Assumption \ref{group.assumption}, and $a$ in the constant in \eqref{newdynamical.def}. 
    \end{lemma}

\begin{proof} 
For $k\ge 1$, 
 we have
\begin{eqnarray*}
\|{\bf C}_{k, k}\|_{{\mathcal B}_\infty}
& = &   \sup_{1\le m\le k}
\sup_{{\pmb \alpha}\in  \Z^{d}_{+, m}/{\mathcal G}} 
\Big(a^{-1} \sum_{ {\pmb \beta}\in \Z^{d}_{+, m-1}/{\mathcal G} }
|A_{\pmb \alpha, \pmb \beta}|
+ \sum_{ {\pmb \beta}\in \Z^{d}_{+, m}/{\mathcal G} }
|A_{\pmb \alpha, \pmb \beta}|\Big)\nonumber\\
& \le &  \sup_{1\le m\le k}\Bigg[
\sup_{{\pmb \alpha}\in  \Z^{d}_{+, m}/{\mathcal G}}  
\Big(a^{-1}    \sum_{ {\pmb \beta}\in \Z^{d}_{+, m-1}/{\mathcal G} }   \sum_{{\pmb \alpha}-{\bf e}_i\in [{\pmb \beta}]} 
      \langle {\pmb \alpha}, {\bf e}_i\rangle  |\langle {\bf F}_0(t), {\bf e}_i\rangle|\nonumber\\ 
& &  +      
\sum_{ {\pmb\beta}\in \Z_{+,m}^{d}/{\mathcal G}}
   \sum_{{\pmb\gamma}\in [{\pmb\beta}]_{{\mathcal G}}}\sum_{i=1}^{d}
     \langle {{\pmb \alpha}}, {\bf e}_i\rangle |\langle 
       {\F}_{{\pmb\gamma}- {\pmb \alpha}+{\bf e}_i}(t), {\bf e}_i\rangle|\Big)\Bigg]\nonumber\\
       & \le & 
       \sup_{1\le m\le k}\Bigg[
\sup_{{\pmb \alpha}\in  \Z^{d}_{+, m}/{\mathcal G}}  
\Big(a^{-1}   \sum_{i=1}^d  
      \langle {\pmb \alpha}, {\bf e}_i\rangle  |\langle {\bf F}_0(t), {\bf e}_i\rangle|\nonumber \\
      & &  +      
\sum_{ {\pmb\beta}\in \Z_{+,m}^{d}}
  \sum_{i=1}^{d}
     \langle {{\pmb \alpha}}, {\bf e}_i\rangle |\langle 
       {\F}_{{\pmb\beta}- {\pmb \alpha}+{\bf e}_i}(t), {\bf e}_i\rangle|\Big) \Bigg]\nonumber\\   
       & \le & 
       \sup_{1\le m\le k} 
 \Big( \frac{D_0}{a} +\frac{D_1}{R}\Big) m \le   \Big( \frac{D_0}{a}+\frac{D_1}{R}\Big)  k,     
\end{eqnarray*}
where the first  inequality  holds by  \eqref{yalpha.eq2} and 
\eqref{yalpham.eq12},  and the third one  follows from Assumption \ref{group.assumption}, and the observation
$\sum_{i=1}^{d} \langle  {\pmb \alpha}, {\bf e}_i\rangle=m$ for $
{\pmb \alpha}\in {\mathbb Z}_{+, m}^d, 1\le m\le k$.
This proves \eqref{maintheoremanalytic.lem1.eq1}.

For $1\le k<l$, applying similar argument we obtain that 
\begin{equation*}
\|  {\bf C}_{k,l}(t)\|_{ {\mathcal B}_\infty}
 \le   \sup_{1\le m\le k}
\sup_{{\pmb \alpha}\in  \Z^{d}_{+, m}/{\mathcal G}} 
\sum_{ {\pmb\beta}\in \Z_{+,l-k+m}^{d}}\sum_{i=1}^{d}
     \langle {{\pmb \alpha}}, {\bf e}_i\rangle |\langle 
       {\F}_{{\pmb\beta}- {\pmb \alpha}+{\bf e}_i}(t), {\bf e}_i\rangle|
       \le     D_2k R^{k-l+1}.
\end{equation*}
This proves   \eqref{maintheoremanalytic.lem1.eq2} and 
completes the proof. 
\end{proof}

\smallskip

To  prove Theorem \ref{main.thm},  we recall two technical lemmas in \cite{Amini2022}.

\begin{lemma}\label{maintheorem.lem3}
	Let 
	 the vector-valued function ${\bf b}(t), t\ge 0$, be locally bounded on $\ell^\infty(X)$,
	and  the matrix-valued function
	${\bf B}(t), t\ge 0$, has its operator norm on $\ell^\infty(X)$ being uniformly bounded, i.e., 
	\begin{equation*} \label{maintheorem.lem3.eq0a}
		\sup_{0\le t\le u} \|{\bf b}(t)\|_{\infty}<\infty \ {\rm for \ all} \ u<\infty\ \ {\rm and} \ \
		\|{\bf B}\|_{\infty, {\mathcal B}_\infty}:=\sup_{t\ge 0} \|{\bf B}(t)\|_{{\mathcal B}_\infty}<\infty,
	\end{equation*}
   where   $X$ be a finite index set.       
	Then the locally bounded  solution of the  ordinary different equation
	\begin{equation}\label{maintheorem.lem3.eq1}
		\dot{\bf z}(t)= {\bf B}(t) {\bf z}(t)+ {\bf b}(t), \  t\ge 0  \ \ {\rm with \ zero\  initial}\ \  {\bf z}(0)={\bf 0}
	\end{equation}
	in $\ell^\infty(X)$ has the following expression,
	\begin{equation}\label{maintheorem.lem3.eq2}
		{\bf z}(t)=\int_{0}^t {\bf K}(t, s) {\bf b}(s) ds,
	\end{equation}
	where the operator norm of 
	the integral kernel ${\bf K}$ on the bounded sequences satisfies
	\begin{equation}  \label{maintheorem.lem3.eq3}
		\|{\bf K}(t, s)\|_{{\mathcal B}_\infty}\le  \exp\big(\|{\bf B}\|_{\infty,
        {\mathcal B}_\infty}(t-s)\big)
		\ \ {\rm for \ all}\ \  t\ge s\ge 0.
	\end{equation}
\end{lemma}

\begin{lemma}\label{lemma5.4}
    Let $D>0$ and $y_k$, $1\leq k\leq N$, be nonnegative functions satisfying 
    \begin{eqnarray}
        0\leq y_k(t)\leq Dk\int_{0}^te^{Dk(t-s)}\bigg(\sum_{l=k+1}^Ny_l(s)+1\bigg)ds,\ \ t\geq 0,
    \end{eqnarray}
    then 
    \begin{equation}\label{group.thm1.lemmma4}
    y_k(t)\le \frac{k N^{N-k-1}}{(N-k)!} e^{DNt},
 \ \ t\geq 0,
    \end{equation}
    for all $1\leq k\leq N$.
\end{lemma}

Now we  are ready to prove Theorem \ref{main.thm}.

\begin{proof}[Proof of Theorem \ref{main.thm}]
We follow the arguments  used in \cite{Amini2022,  chen2025b}.
Define ${\bf w}_{k, N}(t)= {\bf z}_{k,N}(t)- {\bf z}_k(t), 1\le k\le N$. Then one may verify that
\begin{equation}\label{maintheoremanalytic.newdynamical.def4}
    \Dot{{\mathbf w} }_{k, N}(t) 
    =  {\bf C}_{k,k}(t) {\bf w}_{k, N}(t)+\sum_{l=k+1}^N  {\bf C}_{k,l}(t) {\bf w}_{l, N}(t)-\sum_{l=N+1}^{\infty} {\bf C}_{k,l}(t) {\bf z}_{l}(t)
\end{equation}
with initials $ {\bf w}_{k, N}(0)={\bf 0}$, $1\le k\le N$. 
Then by Lemmas \ref{group.maintheoremanalytic.lem1} and \ref{maintheorem.lem3}, we obtain  
\begin{eqnarray} 
\label{maintheoremanalytic.newdynamical.def5}
    \| {\bf w}_{k, N}(t)\|_\infty &  = &  D_2k \int_{0}^t
    \exp\Big(\frac{D_0R+D_1a}{Ra}  k(t-s)\Big)
\nonumber\\
& &  \times \Big( \sum_{l=k+1}^N  R^{k-l+1} \|{\bf w}_{l, N}(s)\|_\infty
 +  \sum_{l=N+1}^{\infty}  R^{k-l+1} \| {\bf z}_{l}(s)\|_\infty\Big) ds.
\end{eqnarray}

Let $T^*$ be as in \eqref{main.thm.eq4},
take $0<t\le T^*$ and set
\begin{equation} \label{maintheoremanalytic.newdynamical.def7-}
M_0(t)= \max\Bigg\{ a, \Big(\|{\bf x}_0\|_\infty+ \frac{D_0 R(e-1)}{D_1 (e-1)+D_2}\Big)
   \exp\Big(\frac{D_1 (e-1)+D_2}{ R(e-1)} t \Big)-
   \frac{D_0 R(e-1)}{D_1 (e-1)+D_2}
   \Bigg\}.\end{equation} 
Then $M_0(t)$ satisfies \eqref{maintheoremanalytic.lem2.eq1}.
By \eqref {yalpham.eq13} 
and Lemma \ref{maintheoremanalytic.lem2},
we have 
 \begin{equation} \label{maintheoremanalytic.newdynamical.def7}
\|{\bf z}_k(u)\|_\infty \le (M_0(t))^k\  \ {\rm for \ all} \ 0\le u\le t,\  k\geq 1.
\end{equation}
 Set
 $$ W_{k, N}(u)=\frac{(1-1/e) R^{N+1}}{(M_0(t))^{N+1}} R^{-k}\| {\bf w}_{k, N}(u)\|_{\infty},\  1\le k\le N.$$
By  \eqref{maintheoremanalytic.newdynamical.def5},
\eqref{maintheoremanalytic.newdynamical.def7-}, \eqref{maintheoremanalytic.newdynamical.def7}
and Lemma \ref{group.maintheoremanalytic.lem1}, we have
$$
 W_{k, N}(u) \le   D_2R^{-1} k \int_0^u 
\exp\Big(\frac{D_0R+D_1a}{Ra}  k(u-s)\Big) \Big(\sum_{l=k+1}^N  W_{l, N}(s)+1\Big) ds
$$
This together with   Lemma \ref{lemma5.4} implies that
 \begin{equation*}
    W_{k, N}(u)\leq 
      \frac{kN^{N-k-1}}{(N-k)!}\exp\Big(\max\Big(\frac{D_2}{R}, \frac{D_0 R+D_1a}{aR}\Big)Nu\Big), \  0\le u\le t.
 \end{equation*}
Therefore we get 
\begin{eqnarray*}   \label{maintheoremanalytic.newdynamical.def8}
 & & \|{\bf z}_{k,N}(t)- {\bf z}_k(t)\|_{\infty}
 =  
\frac{ e ( M_0(t))^{N+1} R^k} {(e-1) R^{N+1}}  W_{k, N}(t)\nonumber\\
& \le & \frac{ e k R^k (M_0(t))^{N+1}  N^{N-k-1}    } {(e-1) R^{N+1}  (N-k)!} \exp\Big(\max\Big(\frac{D_2}{R}, \frac{D_0R+D_1 a}{Ra}\Big)Nt\Big).
\end{eqnarray*}
This completes the proof. 
\end{proof}

\appendix

\section{Hilbert–Noether invariant theory and symmetry of dynamical systems}
\label{appendix.A}

Let ${\mathcal G}$ be a subgroup of the permutation group 
 ${\mathcal S}_d$ and   denote
the ring of all ${\mathcal G}$-invariant polynomials by $R_{\mathcal G}$. 
 Here we  say
 a polynomial $r$ is {\em  ${\mathcal G}$-invariant}
 if 
 \begin{equation}\label{appendix.eq1} r({\bf x})=r({\bf P}{\bf x})\ \ {\rm for\ all} \  {\bf P}\in {\mathcal G} \ {\rm and} \ {\bf x}\in {\mathbb C}^d.
 \end{equation}
   Clearly, the  ring $R_{\mathcal G}$
 of all ${\mathcal G}$-invariant polynomials is spanned by ${\mathcal G}$-invariant homogeneous polynomials  ${\bf y}_{{\pmb \alpha}}=:r_{\pmb \alpha}({\bf x}), {\pmb \alpha}\in {\mathbb Z}_{++}^d/{\mathcal G}$ in \eqref{yalpha.def}.
In this appendix, we recall some preliminaries on Hilbert–Noether theory on invariant polynomials and 
propose a procedure to  couple the  invariant theory with the initial of the ${\mathcal G}$-equivariant dynamical system \eqref{group.original.eq}  to recover the trajectory  ${\bf x}(t), t\ge 0$, from the generators of the polynomial ring $R_{\mathcal G}$.

 The Hilbert-Noether  finiteness theorem states that the ${\mathcal G}$-invariant  polynomial ring $R_{\mathcal G}$
 is generated by a finite subcollection of  $\{r_{\pmb \alpha}({\bf x})\ |\  {\pmb \alpha}\in {\mathbb Z}_{+, k}^d/{\mathcal G}, 1\le k\le \kappa\}$,  i.e., 
 there exist ${\pmb \alpha}_1, \ldots, {\pmb \alpha}_M\in \cup_{k=1}^\kappa 
 {\mathbb Z}_{+, k}^d/{\mathcal G}$ such that
 \begin{equation} \label{appendix.eq2}
 R_{\mathcal G}=\Big\{ \sum_{m=1}^M q_m({\bf x}) r_{{\pmb \alpha}_m}({\bf x})\ \Big| \ q_m\in R_{\mathcal G}\Big\},
  \end{equation} 
 where  
 $\kappa\le \kappa_{\mathcal G}$ is the Noether bound of the permutation subgroup ${\mathcal G}$ \cite{Derksen2015, Sturmfels2008}.  In practice, you may first enumerate all orbit representatives  $ y_{\pmb \alpha}, {\pmb \alpha}\in {\mathbb Z}^d_{+, k}/{\mathcal G}$, with $1\le k\le \kappa_{\mathcal G}$, and then removes algebraic dependencies using Gr\"obner basis computations, a multivariate and non-linear generalization of both Euclid's algorithm for computing polynomial greatest common divisors and Gaussian elimination for linear systems,  to obtain a generating set for the ${\mathcal G}$-invariant polynomial ring $R_{\mathcal G}$  \cite{Sturmfels2008}.
 For example, we may list  all ${\mathcal C}_4$-invariant homogeneous polynomials
$y_{\pmb \alpha}, {\pmb \alpha}\in {\mathbb Z}_{+, k}^4/{{\mathcal C}_4}$
of degree $k=1, 2, 3, 4$  as follows:
\begin{equation}\label{Lorenz96.Invariance}
\left\{\begin{array}{l} y_{[1, 0, 0,  0]}= (x_1+x_2+x_3+x_4)/4\\
y_{[1, 1, 0, 0]}=(x_1x_2+ x_2x_3+x_3x_4+x_4x_1)/4\\
y_{[1, 0, 1, 0]}=(x_1x_3+x_2x_4)/2\\
y_{[2, 0, 0, 0]}= (x_1^2+x_2^2+x_3^2+x_4^2)/4\\
y_{[1, 1, 1, 0]}=(x_1x_2x_3+ x_2x_3x_4+x_3x_4x_1+x_4x_1x_2)/4\\
y_{[2, 1, 0, 0]}=(x_1^2x_2+x_2^2x_3+x_3^2x_4+x_4^2x_1)/4\\
y_{[2, 0, 1, 0]}=(x_1^2x_3+x_2^2x_4+x_3^2x_1+x_4^2 x_2)/4\\
y_{[2, 0, 0, 1]}=(x_1^2x_4+x_2^2x_1+x_3^2 x_2+x_4^2 x_3)/4\\
y_{[3, 0, 0, 0]}=(x_1^3+x_2^3+x_3^3+x_4^3)/4\\
y_{[1, 1, 1, 1]}=x_1x_2x_3x_4\\
y_{[2, 1, 1, 0]}=(x_1^2x_2x_3+x_2^2x_3x_4+x_3^2x_4x_1+x_4^2x_1x_2)/4\\
y_{[2, 1, 0, 1]}=(x_1^2x_2x_4+x_2^2x_3x_1+x_3^2x_4x_2+x_4^2x_1x_3)/4\\
y_{[2, 0, 1, 1]}=(x_1^2x_3x_4+x_2^2x_4x_1+x_3^2x_1x_2+x_4^2x_2x_3)/4\\
y_{[2, 2, 0, 0]}=(x_1^2x_2^2+x_2^2x_3^2+x_3^2x_4^2+x_4^2x_1^2)/4\\
y_{[2, 0, 2, 0]}=(x_1^2x_3^2+x_2^2x_4^2)/2\\
y_{[3, 1, 0, 0]}=(x_1^3x_2+x_2^3x_3+x_3^3x_4+x_4^3x_1)/4\\
y_{[3, 0, 1, 0]}=(x_1^3x_3+x_2^3x_4+x_3^3x_1+x_4^3 x_2)/4\\
y_{[3, 0, 0, 1]}=(x_1^3x_4+x_2^3x_1+x_3^3 x_2+x_4^3 x_3)/4\\
y_{[4, 0, 0, 0]}=(x_1^4+x_2^4+x_3^4+x_4^4)/4,
\end{array}\right.
\end{equation}
and use Gr\"obner basis computations to conclude that  the ${\mathcal C}_4$-invariant polynomial ring 
  is generated by 
$y_{[1, 0, 0, 0]}$, $y_{[1, 1, 0, 0]}$, $y_{[1, 0, 1, 0]}$, $y_{[1, 1, 1, 0]}$ and $y_{[1, 1, 1, 1]}$ in \eqref{Lorenz96.Invariance}.  Using similar procedure,  we can show that  ${\mathcal S}_3$-invariant homogeneous polynomials
$y_{\pmb \alpha}, {\pmb \alpha}\in {\mathbb Z}_{+, k}^3/{{\mathcal S}_3}$
of degree $k=1, 2, 3$ have the following explcit expression,
$$
\left\{\begin{array}{l} y_{[1, 0, 0]}= (x_1+x_2+x_3)/3\\
y_{[1, 1, 0]}=(x_1x_2+ x_1x_3+ x_2x_3)/3\\
y_{[2, 0, 0]}= (x_1^2+x_2^2+x_3^2)/3\\
y_{[1, 1, 1]}=x_1x_2x_3\\
y_{[2, 1, 0]}=(x_1^2x_2+x_1^2x_3+x_2^2x_1+x_2^2x_3+x_3^2x_1+x_3^2x_2)/6\\
y_{[3, 0, 0]}=(x_1^3+x_2^3+x_3^3)/3,
\end{array}\right.$$
and the ${\mathcal S}_3$-invariant polynomial ring is generated by $y_{[1, 0, 0]}, y_{[1, 1, 0]},, y_{[1, 1, 1]}$.

The Hilbert-Noether separation theorem states that for any ${\bf x}_1, {\bf x}_2\in {\mathbb C}^d$ in different orbits, i.e., ${\bf x}_2\ne {\bf P} {\bf x}_1$ for all ${\bf P}\in {\mathcal G}$, there exists a ${\mathcal G}$-invariant polynomial $r\in R_{\mathcal G}$ such that
$r({\bf x}_1)\ne r({\bf x}_2)$ \cite{Kemper2009}.
 Therefore, we conclude from the Hilbert-Noether separation theorem 
that $r_{ {\pmb \alpha}_m}({\bf x}_1)= r_{ {\pmb \alpha}_m}({\bf x}_2), 1\le m\le M$ if and only if
${\bf x}_2={\bf P} {\bf x}_1$ for some ${\bf P}\in {\mathcal G}$, where  $r_{{\pmb \alpha}_1}, \ldots,  r_{{\pmb \alpha}_M}$ is a generator of the  polynomials  ring $R_{\mathcal G}$ in \eqref{appendix.eq2}.  Hence we have the following conclusion.

\begin{theorem}\label{HNseparation.thm}
The orbit ${\bf P}{\bf x}, {\bf P}\in {\mathcal G}$, is uniquely determined  by the generator
$r_{ {\pmb \alpha}_m}({\bf x})$, $1\le m\le M$ of the ${\mathcal G}$-invariant polynomial ring $R_{\mathcal G}$.    
\end{theorem}

Let  ${\bf x}=[x_1, \ldots, x_d]^\top\in {\mathbb R}^d$ be the state variable of the ${\mathcal G}$-invariant dynamical system \eqref{group.original.eq},
and  $Q(w, {\bf x})=(w-x_1)\cdots (w-x_d)$ be the monic polynomial whose roots are the components
$x_p, 1\le p\le d$.
Then one may verify that 
$$Q(w)=w^d-c_1({\bf x}) w^{d-1}+\cdots+ (-1)^{d-1} c_{d-1}({\bf x}) w+ (-1)^d c_{d}({\bf x}),$$
where $c_p({\bf x})$ are ${\mathcal S}_d$-invariant (hence ${\mathcal G}$-invariant) homogeneous polynomials of degree $p, 1\le p\le d$. This together with the definition of $y_{\pmb \alpha}:=r_{\pmb \alpha}({\bf x}), \pmb \alpha\in \cup_{p=1}^d {\mathbb Z}_{+, p}^d/{\mathcal G}$, implies that
\begin{equation}\label{appendix.eq3}
c_p({\bf x})=\sum_{\pmb \alpha \in {\mathbb Z}_{+, p}^d} d_{p, \pmb\alpha} r_{\pmb \alpha}({\bf x})\end{equation}
for some  suitable coefficients $d_{p, \pmb \alpha}, \pmb \alpha\in \cup_{p=1}^d {\mathbb Z}_{+, p}^d/{\mathcal G}$.
Define
$$Q_N(w)= w^d-c_{1, N}w^{d-1}+\cdots+ (-1)^{d-1} c_{d-1, N} w+ (-1)^d c_{d, N} $$
and denote its root vector by
${\bf x}_N=[x_{1, N}, \ldots, x_{d, N}]^\top$,  
where $y_{\pmb \alpha, 0, N},  \pmb \alpha\in {\mathbb Z}^d_{++}/{\mathcal G} $ are given in \eqref{finitesection.def}, and 
\begin{equation} \label{appendix.eq4}
c_{p, N}=\sum_{\pmb \alpha \in {\mathbb Z}_{+, p}^d} d_{p, \pmb \alpha} y_{\pmb \alpha, 0, N}, \ 1\le p\le d.\end{equation}
 By 
\eqref{approximation.eq0}, \eqref{appendix.eq3}  and \eqref{appendix.eq4},
and the  perturbation theorem for roots of a polynomial, 
there exists a permutation
${\bf Q}\in {\mathcal S}_d$ such that ${\bf Q} {\bf x}_N$  should provide  a good approximation to the state variable ${\bf x}$ for large truncation order $N$
\cite{Rainer2023}. 

We now propose a procedure to  find a permutation ${\bf Q}\in {\mathcal S}_d$ 
such that the permuted vector  ${\bf Q} {\bf x}_N$ can be used as an approximate state variable.
First we solve the following finite optimization problem:
\begin{equation} \label{appendix.eq5}
{\bf Q}_1=\arg\min_{{\bf Q}\in {\mathcal S}_d} \sum_{m=1}^M |r_{\pmb \alpha_m}({\bf Q}{\bf x}_N)- y_{\pmb \alpha_m, 0, N}|^2,
\end{equation}
where ${\bf y}_{\pmb \alpha_m}:=r_{\pmb \alpha_m}({\bf x}), 1\le m\le M$, is given in Theorem 
\ref{HNseparation.thm}.
The solution of the above minimization problem is not unique, in particular, we see  that
${\bf P}{\bf Q}_1, {\bf P}\in {\mathcal G}$, are solutions of the above minimization problem if  ${\bf Q}_1\in {\mathcal S}_d$ is. 
Next,  we determine a permutation 
${\bf P}_1$ by solving the following finite optimization problem
\begin{equation} \label{appendix.eq6} 
{\bf P}_1=\arg\min_{{\bf P}\in {\mathcal  G}} 
\sum_{m=1}^M \|{\bf P}{\bf Q}_1{\bf x}_N- {\bf x}_0\|_2^2,
\end{equation}
 where ${\bf x}_0$ is  the initial  of the ${\mathcal G}$-equivariant dynamical system \eqref{group.original.eq}.
For an accurate approximation of the state variable ${\bf x}$, 
the ideal choice in \eqref{appendix.eq6} would be to replace   ${\bf x}_0$
by the actual state 
 ${\bf x}$, however it is not available. 
 Since the state trajectory is continuous in time, the state does not deviate significantly from its initial value over a  short time range and then we may use ${\bf x}_0$ as a surrogate in the optimization
 \eqref{appendix.eq6}.  With the resulting permutation   ${\bf P}_1$, 
  the permuted vector ${\bf P}_1{\bf Q}_1 {\bf x}_N$   can then be used as an approximation of the state vector 
 ${\bf x}$
 over a short time interval
 through the finite‑section approximation of our proposed Carleman linearization. Numerical examples demonstrating the above recovery of state trajectories for the Lorenz--96 system are presented in Section~\ref{simulation.section}.

\medskip
 
{\bf Acknowledgement}: \  This work was supported partly by ONR N00014-23-1-2779 and N00014-26-1-2246. In preparing
this paper, we made use of Microsoft Copilot to assist with phrasing refinements and stylistic
improvements.

\end{document}